\documentclass[11pt,a4paper]{article}
\usepackage[left=26mm,right=26mm,top=25mm,bottom=26mm,headheight=15pt]{geometry}
\usepackage{amsmath,amssymb,amsthm,mathtools,mathrsfs,bm}
\usepackage{enumitem,titlesec,xurl}
\titleformat{\section}[block]{\normalfont\Large\bfseries\filcenter}{\thesection}{0.7em}{}
\titleformat{\subsection}[block]{\normalfont\large\bfseries\filright}{\thesubsection}{0.7em}{}
\titlespacing{\section}{0pt}{2.6ex plus 0.8ex minus 0.3ex}{1.3ex plus 0.3ex}
\titlespacing{\subsection}{0pt}{2.0ex plus 0.6ex minus 0.2ex}{0.9ex plus 0.2ex}
\usepackage[unicode,colorlinks=true,linkcolor=blue,citecolor=blue,urlcolor=blue]{hyperref}
\hypersetup{pdftitle={Structure of Common Zeros of Exponential Polynomials},pdfauthor={Qing-Ye Yao}}
\allowdisplaybreaks[2]
\setlist[enumerate]{label=\textup{(\roman*)},leftmargin=2.5em,itemsep=0.2em,topsep=0.3em}
\theoremstyle{plain}
\newtheorem{theorem}{Theorem}[section]
\newtheorem{proposition}[theorem]{Proposition}
\newtheorem{lemma}[theorem]{Lemma}
\newtheorem{corollary}[theorem]{Corollary}
\newtheorem{conjecture}[theorem]{Conjecture}
\theoremstyle{definition}
\newtheorem{definition}[theorem]{Definition}
\newtheorem{example}[theorem]{Example}
\theoremstyle{remark}

\newtheorem*{remarknote}{Remark}

\newcommand{\C}{\mathbb C}\newcommand{\R}{\mathbb R}
\newcommand{\Q}{\mathbb Q}\newcommand{\Z}{\mathbb Z}\newcommand{\N}{\mathbb N}\newcommand{\E}{\mathscr E}
\newcommand{\A}{\mathbb A}\newcommand{\PP}{\mathbb P}
\newcommand{\Gm}{\mathbb G_m}\newcommand{\ii}{\mathrm i}
\newcommand{\vct}[1]{\bm{#1}}
\newcommand{\PhiQ}{\Phi_{\vct{q}}}\newcommand{\PsiQ}{\Psi_{\vct{q}}}
\newcommand{\calZ}{\mathcal Z}\newcommand{\calI}{\mathcal I}
\newcommand{\Rr}{\C[Z,X_1^{\pm1},\ldots,X_r^{\pm1}]}
\newcommand{\cf}{\mathrm{cf}}\newcommand{\pos}{\mathrm{pos}}
\newcommand{\Zar}{\mathrm{Zar}}\newcommand{\dd}{\,\mathrm d}
\DeclareMathOperator{\RePart}{Re}\DeclareMathOperator{\ImPart}{Im}
\DeclareMathOperator{\ord}{ord}\DeclareMathOperator{\rk}{rank}
\DeclareMathOperator{\td}{trdeg}
\DeclareMathOperator{\Sing}{Sing}\DeclareMathOperator{\Ht}{Ht}
\DeclareMathOperator{\poly}{poly}
\title{Structure of Common Zeros of Exponential Polynomials}
\author{Qing-Ye Yao}
\date{}
\begin{document}
\setlength{\parindent}{1.5em}
\maketitle
\begin{abstract}
We prove that the common zero set of two coprime exponential polynomials with polynomial coefficients and phases decomposes into a finite union \(U\) of preimages of \(\Z\) under nonconstant polynomials and a remainder. The number of remaining zeros in \(|z|\le R\) grows at most polylogarithmically in \(R\), and both \(U\) and the remainder are uniquely determined by the common zero set. For linear phases, this bound applies to all common zeros. Assuming Schanuel's conjecture, the remainder is finite, which establishes a generalization of Shapiro's conjecture.
\end{abstract}
\noindent\textbf{Keywords.} Exponential polynomials, common zeros,
Shapiro's conjecture, restricted sub-Pfaffian sets, Ax–Schanuel theorem, Schanuel's conjecture.
\par\smallskip\noindent\textbf{MSC 2020.} 30C15, 11J81, 30D35, 03C64.

\section{Introduction}\label{sec:intro}
\subsection{Background and motivation}

An \emph{exponential polynomial} is an entire function of the form
\[
 f(z)=\sum_{j=1}^{m}p_j(z)e^{q_j(z)},
\]
where \(m\in\N\), \(p_j(z)\in\C[z]\setminus\{0\}\), \(q_j(z)\in\C[z]\), and the polynomials \(q_j(z)-q_j(0)\) are pairwise distinct (see~\cite{HITW}). For \(m=0\) we set \(f\equiv 0\).
In this representation, the \(p_j(z)\) are the \emph{polynomial coefficients} of \(f\), and the \(q_j(z)\) are the \emph{polynomial phases} of \(f\).
If every phase has degree at most \(1\), we call \(f\) an \emph{exponential polynomial with linear phases}. If, in addition, all the coefficients \(p_j\) are constant, we call it an \emph{exponential sum}.

Let \(\E\) be the integral domain of all exponential polynomials, and let \(\E'\subseteq\E\) be the subring of exponential sums.
The units of \(\E\) form the group \(\E_0=\{ce^{q(z)} : c\in\C^\times,\, q\in\C[z]\}\), and those of \(\E'\) form \(\E'\cap\E_0\).
Two nonzero elements of \(\E\) (respectively, \(\E'\)) are \emph{coprime} if they have no nonunit common factor in \(\E\) (respectively, \(\E'\)).

Unlike coprime polynomials in \(\C[z]\), coprime elements of \(\E\) can have common zeros.
For exponential sums, H.~L.~Montgomery~\cite[Problem~66]{Montgomery} stated the following conjecture, attributed to H.~S.~Shapiro~\cite{Shapiro,VdPT}.

\begin{conjecture}[Shapiro's conjecture]\label{conj:shapiro}
Let \(f,g\in\E'\) be nonzero. If \(f\) and \(g\) have infinitely many common zeros, then \(f\) and \(g\) have a common nonunit factor \(h\in\E'\).
\end{conjecture}

\noindent Equivalently, two exponential sums that are coprime in \(\E'\) have only finitely many common zeros.
The conjecture remains open. Van der Poorten and Tijdeman~\cite{VdPT} proved it unconditionally when one of the sums is, up to a unit, a polynomial in \(e^{az}\) for some \(a\in\C\). D'Aquino, Macintyre, and Terzo~\cite{DMT} proved it for arbitrary exponential sums assuming the numerical form of Schanuel's conjecture.
Recent work on Shapiro's conjecture also treats exponential polynomials with linear phases: D'Aquino and Eterovi\'c~\cite{DE} extended the finiteness result of~\cite{DMT} to polynomial coefficients (in the more general setting of LEC-fields satisfying Schanuel's conjecture).

Once phases of higher degree (\(d\ge2\)) are allowed, two exponential polynomials can be coprime in \(\E\) and still have infinitely many common zeros. For example, let
\begin{equation}\label{eq:intro-example}
 f(z)=(z-\ii)(e^{2\pi\ii z}-1),\qquad g(z)=e^{2\pi\ii z^2}-1.
\end{equation}
The zero sets of \(f\) and \(g\) are \(\{\ii\}\sqcup\Z\) and \(\{z\in\C : z^2\in\Z\}\), respectively. Thus the common zero set of \(f\) and \(g\) is precisely \(\calZ=\{\ii\}\sqcup\Z\), even though \(f\) and \(g\) are coprime in \(\E\) (see Example~\ref{ex:intro-coprime}). Motivated by this example, we propose the following generalization of Shapiro's conjecture.

\begin{conjecture}\label{conj:gen-shapiro}
Let \(f,g\in\E\) be nonzero and coprime, and let \(d\) be the largest degree of any polynomial phase occurring in \(f\) or \(g\).
Then the common zero set \(\calZ=\{a\in\C:f(a)=g(a)=0\}\) of \(f\) and \(g\) can be written as
\[
 \calZ=E\sqcup\left(\bigcup_{j=1}^{m}Q_j^{-1}(\Z)\right),
\]
where \(m\in\N\), the set \(E\subseteq\C\) is finite, and the polynomials \(Q_1,\ldots,Q_m\in\C[z]\) satisfy \(1\le\deg Q_j\le\lfloor d/2\rfloor\). For \(m=0\) we take \(\cup_{j=1}^mQ_j^{-1}(\Z)=\varnothing\).
\end{conjecture}
\noindent When \(d=1\), we have \(\lfloor d/2\rfloor=0\) and hence \(\calZ=E\). In this case Conjecture~\ref{conj:gen-shapiro} reduces to finiteness for linear phases and includes Conjecture~\ref{conj:shapiro} for exponential sums.

In the next subsection, we state our unconditional and conditional results toward Conjecture~\ref{conj:gen-shapiro}.

\subsection{Main results}

To study the common zeros of coprime exponential polynomials, we first reformulate them geometrically as the preimage of an algebraic set in \(\A^1\times\Gm^r\) under a holomorphic curve.
Let \(r\in\N\), and let \(\vct{q}=(q_1,\ldots,q_r)^{\mathsf T}\in\C[z]^r\) be a column vector of polynomials that are linearly independent over \(\Q\) modulo constants, in the sense that
\begin{equation}\label{eq:independence}
 \forall\vct{\alpha}\in\Z^r\setminus\{\mathbf{0}\},\ \vct{\alpha}\cdot\vct{q}\notin\C.
\end{equation}
Write \(d=\max_{1\le j\le r}\deg q_j\), with \(d=0\) when \(r=0\). Define the torus map and the holomorphic curve by
\[
 \PhiQ(z)=\bigl(e^{2\pi\ii q_1(z)},\ldots,e^{2\pi\ii q_r(z)}\bigr)\in\Gm^r,\qquad
 \PsiQ(z)=\bigl(z,\PhiQ(z)\bigr)\in\A^1\times\Gm^r.
\]

Given a pair of nonzero coprime functions \(f,g\in\E\), divide the phases of their exponential terms by \(2\pi\ii\). Their classes in \(\C[z]/\C\) generate a finitely generated torsion-free additive subgroup \(\Gamma\). We call \(\Gamma\) the \emph{phase group} of \(f,g\).
Take \(r=\rk\Gamma\) and choose representatives \(\vct{q}\) of a \(\Z\)-basis, so that~\eqref{eq:independence} holds.
Write \(\mathscr R_r=\Rr\). As we show in Section~\ref{subsec:phase-group}, there is a unique pair of nonzero Laurent polynomials \(F,G\in\mathscr R_r\), coprime in \(\mathscr R_r\), such that
\begin{equation}\label{eq:pair}
 f(z)=F\bigl(z,\PhiQ(z)\bigr),\qquad g(z)=G\bigl(z,\PhiQ(z)\bigr).
\end{equation}
The common zero set of \(f\) and \(g\) is then the preimage \(\PsiQ^{-1}(V(F,G))\) of the algebraic set
\[
 V(F,G)=\{(z,\vct{\xi})\in\A^1\times\Gm^r:F(z,\vct{\xi})=G(z,\vct{\xi})=0\}
\]
under the holomorphic curve \(\PsiQ\). Since \(F\) and \(G\) are coprime in the unique factorization domain \(\mathscr R_r\), no height-one prime contains both, and hence \(\dim V(F,G)\le r-1\).

We therefore study the preimage \(\PsiQ^{-1}(V)\) for an arbitrary Zariski closed set \(V\subseteq\A^1\times\Gm^r\) with \(\dim V\le r-1\). Our first main theorem is the following.

\begin{theorem}\label{thm:structure}
Let \(\vct{q}\in\C[z]^r\) satisfy~\eqref{eq:independence}, and let \(V\subseteq\A^1\times\Gm^r\) be a Zariski closed set with \(\dim V\le r-1\).
There exist a finite (possibly empty) family of polynomials \(Q_1,\ldots,Q_m\in\C[z]\) with \(1\le\deg Q_j\le d/2\) and a nonnegative integer \(B_r\) depending only on \(r\) such that
\[
 U:=\bigcup_{j=1}^{m}Q_j^{-1}(\Z)\subseteq\PsiQ^{-1}(V),
\]
and the remainder \(\calI=\PsiQ^{-1}(V)\setminus U\) satisfies
\[
 \#\{z\in\calI:|z|\le R\}=O(\log^{B_r} R).
\]
Moreover, the sets \(U\) and \(\calI\) satisfying these properties are uniquely determined by \(\PsiQ\) and \(V\).
\end{theorem}

For every \(d\ge2\), the degree bound \(d/2\) in Theorem~\ref{thm:structure} is sharp (see Example~\ref{ex:sharp}). Applying Theorem~\ref{thm:structure} to the coprime pair \(f,g\in\E\) in~\eqref{eq:pair} with \(V=V(F,G)\) yields the following corollary.

\begin{corollary}\label{cor:intro-coprime}
Let \(f,g\in\E\) be nonzero and coprime, with the representation~\eqref{eq:pair}, and let \(B_r\) be as in Theorem~\ref{thm:structure}.
There exists a finite (possibly empty) family of polynomials \(Q_1,\ldots,Q_m\in\C[z]\) with \(1\le\deg Q_j\le d/2\) such that the common zero set \(\calZ\) of \(f\) and \(g\) satisfies
\[
 U:=\bigcup_{j=1}^{m}Q_j^{-1}(\Z)\subseteq\calZ,\qquad
 \#\{z\in\calZ\setminus U:|z|\le R\}=O(\log^{B_r} R).
\]
Moreover, the set \(U\) and the remainder \(\calZ\setminus U\) satisfying these properties are uniquely determined by \(f\) and \(g\).
In particular, if \(f\) and \(g\) have linear phases (for example, if they are coprime exponential sums), then \(U=\varnothing\) and
\[
 \#\{z\in\calZ:|z|\le R\}=O(\log^{B_r} R).
\]
\end{corollary}

\begin{remarknote}
For coprime exponential sums (constant coefficients and linear phases), a polylogarithmic bound of this form was independently noted by Gal Binyamini in a 2025 lecture~\cite[40:16--47:53]{BinyaminiIAS2025}.
\end{remarknote}

Common zeros of exponential polynomials satisfy algebraic relations involving both the phases and their exponentials, thus proving finiteness is connected to transcendental number theory (see~\cite{DMT} for exponential sums). To strengthen the polylogarithmic bound in Theorem~\ref{thm:structure} to finiteness in our general setting, we recall the numerical form of Schanuel's conjecture.

\begin{conjecture}[Schanuel's conjecture, {\cite[p.~597]{DMT}}]\label{conj:schanuel}
If \(a_1,\ldots,a_m\in\C\) are linearly independent over \(\Q\), then
\[
 \td_\Q\Q(a_1,\ldots,a_m,e^{a_1},\ldots,e^{a_m})\ge m.
\]
\end{conjecture}

\begin{theorem}\label{thm:intro-schanuel}
Assume Conjecture~\ref{conj:schanuel}. Then, under the hypotheses of Theorem~\ref{thm:structure}, the remainder \(\calI\) in Theorem~\ref{thm:structure} is finite. In particular, Conjecture~\ref{conj:gen-shapiro} holds.
\end{theorem}

\begin{remarknote}
In particular, for \(d=1\), Theorem~\ref{thm:intro-schanuel} gives another proof that two coprime exponential polynomials with linear phases over \(\C\) have only finitely many common zeros under Conjecture~\ref{conj:schanuel}. D'Aquino and Eterovi\'c~\cite[Theorem~6.7]{DE} prove this finiteness statement over any LEC-field satisfying the same conjecture.
\end{remarknote}

Theorem~\ref{thm:structure} also has a consequence for value distribution on algebraic tori.
For any Zariski dense holomorphic curve \(\Phi:\C\to\Gm^r\) and any Zariski closed subset \(Y\subseteq\Gm^r\) of codimension at least \(2\), the second main theorem of Noguchi, Winkelmann, and Yamanoi~\cite{NWY} gives
\[
 N_\Phi(Y,R)=o\bigl(T_\Phi(R)\bigr)
\]
outside an exceptional set of finite linear measure, where \(N_\Phi(Y,R)\) is the integrated counting function of \(\Phi^{-1}(Y)\) counted with intersection multiplicities and \(T_\Phi(R)\) is the Nevanlinna characteristic function of \(\Phi\) (see~\cite{NWY,LW} for the definitions).
For coprime polynomials, Levin and Wang~\cite{LW} obtained corresponding greatest common divisor bounds.
When every coordinate of \(\Phi\) has finite order, meaning \(\limsup_{R\to\infty}(\log T_\Phi(R))/\log R<\infty\), \(\Phi\) takes the form \(\PhiQ\) with \(\vct{q}\in\C[z]^r\) satisfying~\eqref{eq:independence}, its order is \(d=\max_j\deg q_j\ge1\), and \(T_\Phi(R)\asymp R^d\).
In this case, Theorem~\ref{thm:structure} yields both a structural description of \(\Phi^{-1}(Y)\) and a sharper estimate without an exceptional set as follows (see Section~\ref{subsec:weighted-counts} for the proof).
\begin{corollary}\label{cor:intro-nwy}
Let \(\Phi:\C\to\Gm^r\) be a Zariski dense holomorphic curve of finite order \(d\), let \(Y\subseteq\Gm^r\) be a Zariski closed subset of codimension at least \(2\), and let \(B_r\) be as in Theorem~\ref{thm:structure}.
Then there exists a finite (possibly empty) family of polynomials \(Q_1,\ldots,Q_m\in\C[z]\) with \(1\le\deg Q_j\le d/2\) such that \(U:=\bigcup_{j=1}^{m}Q_j^{-1}(\Z)\subseteq\Phi^{-1}(Y)\) and
\[
 \#\{z\in\Phi^{-1}(Y)\setminus U:|z|\le R\}=O(\log^{B_r} R).
\]
In particular, without an exceptional set,
\[
 N_\Phi(Y,R)=\begin{cases}
  O(\log^{B_r+1} R), & d=1,\\
  O(R^{\lfloor d/2\rfloor}), & d\ge2.
 \end{cases}
\]
\end{corollary}

\subsection{Outline of the proof}

The proofs of our main theorems, Theorems~\ref{thm:structure} and~\ref{thm:intro-schanuel}, proceed in three main steps.

\textbf{Step 1 (Sections~\ref{sec:algebra}--\ref{sec:proofs}).}
We separate the affine and torus variables of \(V\subseteq\A^1\times\Gm^r\) by isolating the set \(W(V)\) of points \(\vct{\xi}\in\Gm^r\) for which \(\A^1\times\{\vct{\xi}\}\subseteq V\).
Away from its positive-dimensional torus cosets, Laurent's theorem~\cite{Laurent} yields only finitely many points \(\vct{\beta}=e^{2\pi\ii\vct{\lambda}}\) for which the translated curve \(C_{\vct{q}}-\vct{\lambda}\) is defined over \(\Q\), and normalization decomposes each such fiber into a finite set and finitely many sets \(Q_j^{-1}(\Z)\) with \(\deg Q_j\le d/2\).
For the positive-dimensional cosets in \(W(V)\), there is a finite family \(\mathcal H\) of positive-dimensional subtori such that every such coset lies in a translate of some \(H\in\mathcal H\) inside \(W(V)\). Passing to the quotient tori \(\Gm^r/H\) (\(H\in\mathcal H\)) strictly lowers \(r\), so the recursion terminates after finitely many steps.

\textbf{Step 2 (Sections~\ref{sec:incidence}--\ref{sec:ax}).}
For \(|z|\le R\), each remaining point gives an integer parameter vector of bounded height in a restricted sub-Pfaffian incidence set. Cell decomposition~\cite{BV} splits this set into finitely many continuous definable branches, and by~\cite{BNZ} the integer points in each branch domain are covered by \(O(\log^{B_r} R)\) basic blocks. On any single block, the one-variable Ax theorem~\cite{Ax} leaves only two possibilities: either \(z\) is constant or \(\PhiQ(z)\) is constant. Combining this with the uniform fiber bound outside the rational translates gives the polylogarithmic estimate of Theorem~\ref{thm:structure}. Integrated counts then follow from a Wronskian bound on zero multiplicities.

\textbf{Step 3 (Section~\ref{sec:schanuel}).}
Assume Conjecture~\ref{conj:schanuel}, and suppose there are infinitely many remaining points. Passing to a suitable quotient torus, we obtain an infinite subset whose phase values lie in a fixed finite-dimensional \(\Q\)-vector space. Laurent's theorem~\cite{Laurent} and Galois automorphisms produce an affine curve \(B\) over \(\Q\) with infinitely many integer points. Embedding the relevant field into \(\Q_p\) via Cassels's theorem~\cite{Cassels}, we interpolate the exponentials locally at a \(p\)-adic accumulation point. The formal power series form of Ax's theorem~\cite{Ax} then implies that \(W(V)\) contains a torus coset, giving a contradiction.

\paragraph*{Notation and conventions.}
We set \(\N=\{0,1,2,\ldots\}\) and \(\C^\times=\C\setminus\{0\}\). Standard algebraic geometry conventions (dimension, irreducibility, coordinate rings, and Zariski closure) follow~\cite[Chapters~I--II]{Hartshorne}, and all algebraic sets carry their reduced structure. Bold italic denotes vectors and multi-indices, ordinary italic denotes scalars and components, and tuples of phases are written as column vectors.

\paragraph*{Use of AI tools.}
The author used Gemini~4~and ChatGPT~6.2~Astra for translation, language polishing, and proofreading. These tools were also used to compute exploratory examples of common zeros of exponential polynomials. All mathematical arguments, proofs, and text were independently verified by the author. The author takes full responsibility for the content of the manuscript.

\section{Phases, algebraic sets, and quotient tori}\label{sec:algebra}

\subsection{Phase groups and common zero sets}\label{subsec:phase-group}

We first recall the linear independence of exponential functions over \(\C[z]\), which determines when a Laurent polynomial vanishes identically along \(\PsiQ\).

\begin{lemma}[{\cite[Section~2]{HITW}}]\label{lem:independence}
Suppose that \(q_1,\ldots,q_s\in\C[z]\) satisfy \(q_j-q_k\notin\C\) for all \(j\ne k\).
Then \(e^{q_1},\ldots,e^{q_s}\) are linearly independent over \(\C[z]\).
\end{lemma}

Given a phase vector \(\vct{q}=(q_1,\ldots,q_r)^{\mathsf T}\in\C[z]^r\) satisfying~\eqref{eq:independence}, consider the evaluation homomorphism
\[
 \mathrm{ev}_{\vct{q}}:\mathscr R_r\longrightarrow\mathcal O(\C),\qquad
 F(Z,\vct{X})\longmapsto F\bigl(z,\PhiQ(z)\bigr),
\]
whose image is the subring \(\E_{\vct{q}}:=\C\bigl[z,e^{\pm2\pi\ii q_1},\ldots,e^{\pm2\pi\ii q_r}\bigr]\subseteq\E\).
For any nonzero \(F(Z,\vct{X})=\sum_{\vct{\alpha}}p_{\vct{\alpha}}(Z)\vct{X}^{\vct{\alpha}}\in\mathscr R_r\), condition~\eqref{eq:independence} implies that the phase differences \(2\pi\ii(\vct{\alpha}-\vct{\beta})\cdot\vct{q}\) between distinct terms are nonconstant, so \(\mathrm{ev}_{\vct{q}}(F)\not\equiv0\) by Lemma~\ref{lem:independence}.
Thus \(\mathrm{ev}_{\vct{q}}\) induces a ring isomorphism \(\mathscr R_r\xrightarrow{\;\sim\;}\E_{\vct{q}}\). In particular, \(\E_{\vct{q}}\) is a unique factorization domain, and divisibility and coprimality in \(\E_{\vct{q}}\) correspond to those in \(\mathscr R_r\).
Moreover, since \(\mathscr R_r\) is the coordinate ring of \(\A^1\times\Gm^r\), injectivity of \(\mathrm{ev}_{\vct{q}}\) implies that \(\PsiQ(\C)\) is Zariski dense in \(\A^1\times\Gm^r\).
The same applies to \(\vct{q}-\vct{t}\) for every fixed \(\vct{t}\in\R^r\), so \(\Psi_{\vct{q}-\vct{t}}(\C)\) is also Zariski dense in \(\A^1\times\Gm^r\).

Let \(f,g\in\E\) be nonzero, let \(\Gamma\subseteq\C[z]/\C\) be their phase group of rank \(r\), and choose representatives \(\vct{q}=(q_1,\ldots,q_r)^{\mathsf T}\) of a \(\Z\)-basis of \(\Gamma\).
Then \(\vct{q}\) satisfies~\eqref{eq:independence}, and absorbing constant exponential factors into the polynomial coefficients yields unique \(F,G\in\mathscr R_r\) satisfying~\eqref{eq:pair}.
Any other choice of \(\Z\)-basis and representatives \(\tilde{\vct{q}}\) satisfies \(\tilde{\vct{q}}=U\vct{q}+\vct{c}\) for some \(U=(u_{ij})\in\mathrm{GL}_r(\Z)\) and \(\vct{c}=(c_1,\ldots,c_r)^{\mathsf T}\in\C^r\).
The induced change of variables on \(\mathscr R_r\),
\[
 Z\longmapsto Z,\qquad X_i\longmapsto e^{2\pi\ii c_i}\prod_{j=1}^{r}X_j^{u_{ij}}\quad(1\le i\le r),
\]
is a ring automorphism. Hence the subring \(\E_\Gamma:=\E_{\vct{q}}\) and the coprimality of \(F,G\) in \(\mathscr R_r\) are independent of the choice of \(\vct{q}\).

\begin{lemma}\label{lem:coprime-equiv}
Let \(f,g\in\E\) be nonzero, represented as in~\eqref{eq:pair} using any \(\Z\)-basis of their phase group \(\Gamma\).
Then \(f\) and \(g\) are coprime in \(\E\) if and only if \(F\) and \(G\) are coprime in \(\mathscr R_r\).
Moreover, if \(f,g\in\E'\), then \(f\) and \(g\) are coprime in \(\E'\) if and only if they are coprime in \(\E\).
\end{lemma}
\begin{proof}
By the basis-change invariance above, we may assume that each \(q_j\) has zero constant term.
If \(F,G\) have a nonunit common factor in \(\mathscr R_r\), evaluation along \(\PsiQ\) gives a nonunit common factor of \(f,g\) in \(\E\).
Conversely, suppose that \(F,G\) are coprime in \(\mathscr R_r\) and that \(f,g\) share a nonunit common factor \(h\in\E\setminus\E_0\). Write \(f=hu\) and \(g=hv\) with \(u,v\in\E\).
Let \(\Gamma'\subseteq\C[z]/\C\) be the subgroup generated by the phase classes of \(f,g,h,u,v\), of rank \(r'\ge r\), and choose a \(\Z\)-basis of \(\Gamma'\) with representatives having zero constant term.
Then \(h,u,v\) correspond to elements \(H,U_1,U_2\in\mathscr R_{r'}\) with \(H\) a nonunit.
The inclusion \(\Gamma\hookrightarrow\Gamma'\) induces a surjective homomorphism of tori \(\pi_0:\Gm^{r'}\to\Gm^r\) whose kernel has dimension \(r'-r\), so every fiber of \(\pi=\mathrm{id}_{\A^1}\times\pi_0:\A^1\times\Gm^{r'}\to\A^1\times\Gm^r\) has dimension \(r'-r\).
Since \(F,G\) are coprime in the unique factorization domain \(\mathscr R_r\), we have \(\dim V(F,G)\le r-1\), and therefore
\[
 \dim\pi^{-1}\bigl(V(F,G)\bigr)=\dim V(F,G)+(r'-r)\le r'-1.
\]
On the other hand, injectivity of evaluation gives \(\pi^*F=HU_1\) and \(\pi^*G=HU_2\), whence \(V(H)\subseteq\pi^{-1}(V(F,G))\), contradicting \(\dim V(H)=r'\).

Finally, suppose \(f,g\in\E'\). Since the group of units of \(\E'\) is \(\E'\cap\E_0\), coprimality in \(\E\) implies coprimality in \(\E'\).
Conversely, if \(f,g\) are coprime in \(\E'\), then every basis representative \(q_j\) has degree \(1\) and \(\deg_Z F=\deg_Z G=0\).
If \(F,G\) had a nonunit common factor \(H\in\mathscr R_r\), additivity of \(\deg_Z\) would give \(\deg_Z H=0\), so evaluating \(H\) would yield a nonunit common factor of \(f,g\) in \(\E'\), a contradiction.
Hence \(F,G\) are coprime in \(\mathscr R_r\), and therefore \(f,g\) are coprime in \(\E\) by the first assertion.
\end{proof}

\begin{example}\label{ex:intro-coprime}
For the functions \(f\) and \(g\) in~\eqref{eq:intro-example}, set \(\boldsymbol{q}=(z,z^2)^{\mathsf{T}}\), and take \(F=(Z-\ii)(X_1-1)\) and \(G=X_2-1\) in \(\mathscr{R}_2\).
Then \(f(z)=F(z,\Phi_{\boldsymbol{q}}(z))\) and \(g(z)=G(z,\Phi_{\boldsymbol{q}}(z))\), and the components of \(\boldsymbol{q}\) are linearly independent over \(\Q\) modulo constants.
Since \(Z-\ii\), \(X_1-1\), and \(X_2-1\) are pairwise nonassociate irreducibles in the unique factorization domain \(\mathscr{R}_2\), the Laurent polynomials \(F\) and \(G\) are coprime in \(\mathscr{R}_2\).
Lemma~\ref{lem:coprime-equiv} now shows that \(f\) and \(g\) are coprime in \(\E\).
\end{example}

We use the convention \(\dim\varnothing=-\infty\). For a Zariski closed set \(V\subseteq\A^1\times\Gm^r\), define
\begin{equation}\label{eq:coefficient-target-definition}
 W(V)=\{\vct{\xi}\in\Gm^r:\A^1\times\{\vct{\xi}\}\subseteq V\},\qquad
 U(V)=V\setminus\bigl(\A^1\times W(V)\bigr).
\end{equation}

\begin{lemma}\label{lem:coefficient-target-dimension}
For every Zariski closed set \(V\subseteq\A^1\times\Gm^r\) with \(\dim V\le r-1\), the set \(W(V)\) is Zariski closed of dimension at most \(r-2\), and
\begin{equation}\label{eq:mixed-target-split}
 \PsiQ^{-1}(V)=\PhiQ^{-1}\bigl(W(V)\bigr)\sqcup\PsiQ^{-1}\bigl(U(V)\bigr).
\end{equation}
\end{lemma}
\begin{proof}
Let \(V\) be defined by finitely many Laurent polynomials \(A_j(Z,\vct{X})=\sum_k A_{jk}(\vct{X})Z^k\in\mathscr R_r\).
Then \(W(V)\) is defined by the equations \(A_{jk}(\vct{X})=0\) for all \(j,k\), so \(W(V)\) is Zariski closed.
If \(W(V)\ne\varnothing\), then \(\A^1\times W(V)\subseteq V\) implies \(1+\dim W(V)\le\dim V\le r-1\), hence \(\dim W(V)\le r-2\).
Equation~\eqref{eq:mixed-target-split} follows immediately from~\eqref{eq:coefficient-target-definition}.
\end{proof}

Finally, when \(V=V(F,G)\), with \(F=\sum_k Z^k F_k(\vct{X})\) and \(G=\sum_\ell Z^\ell G_\ell(\vct{X})\), \(W(V)\) is given by
\begin{equation}\label{eq:coefficient-target-equations}
 W:=W\bigl(V(F,G)\bigr)=\{\vct{\xi}\in\Gm^r:F_k(\vct{\xi})=G_\ell(\vct{\xi})=0\text{ for all }k,\ell\}.
\end{equation}
More generally, assume that \(\dim V\le r-1\). If \(r=0\), then \(V=\varnothing\) and hence \(\PsiQ^{-1}(V)=\varnothing\).
If \(r=1\), then \(V\) is finite. Since the first coordinate of \(\PsiQ\) is \(z\), each point of \(V\) has at most one preimage, so \(\PsiQ^{-1}(V)\) is finite.
We therefore restrict attention to \(r\ge2\) in what follows.

\subsection{Cosets and quotients by subtori}

The character group of \(\Gm^r\) is \(\Z^r\), with characters \(\vct{X}^{\vct{\alpha}}=\prod_{j=1}^r X_j^{\alpha_j}\).
For a subtorus \(H\subseteq\Gm^r\), let
\[
 L_H=\{\vct{\alpha}\in\Z^r:\vct{\xi}^{\vct{\alpha}}=1\text{ for all }\vct{\xi}\in H\}\subseteq\Z^r.
\]
Then \(L_H\) is a saturated sublattice of \(\Z^r\) . Conversely, each saturated sublattice \(L\subseteq\Z^r\) determines a subtorus
\[
 H_L=\{\vct{\xi}\in\Gm^r:\vct{\xi}^{\vct{\alpha}}=1\text{ for all }\vct{\alpha}\in L\},
 \qquad \dim H_L=r-\rk L,\qquad H_{L_H}=H.
\]
Fix a Zariski closed set \(Y\subseteq\Gm^r\). For each subtorus \(H\subseteq\Gm^r\), set \(Z_H=\{\vct{\xi}\in\Gm^r:\vct{\xi}H\subseteq Y\}\), and define
\begin{equation}\label{eq:coset-locus}
 Y^{\pos}=\bigcup_{\dim H>0} Z_H,\qquad
 Y^{\cf}=Y\setminus Y^{\pos},
\end{equation}
where the union ranges over all positive-dimensional subtori \(H\subseteq\Gm^r\) and \(\vct{\eta}\in\Gm^r\).

\begin{lemma}\label{lem:directions}
Each \(Z_H\) is an \(H\)-invariant closed set. There are finitely many positive-dimensional subtori \(H_1,\ldots,H_s\)
such that every coset \(\vct{\eta}H\subseteq Y\) of a positive-dimensional subtorus \(H\) is contained in some \(\vct{\eta}H_j\subseteq Y\).
Consequently, \(Y^{\pos}=\bigcup_{j=1}^s Z_{H_j}\) is closed.
\end{lemma}
\begin{proof}
Choose a finite system of defining Laurent polynomial equations for \(Y\) of the form
\(A_i(\vct{X})=\sum_{\vct{\alpha}\in S_i}c_{i,\vct{\alpha}}\vct{X}^{\vct{\alpha}}=0\),
where each \(S_i\subseteq\Z^r\) is finite, and set \(S=\bigcup_i S_i\).
Given a subtorus \(H\subseteq\Gm^r\), use the equivalence relation
\[
 \vct{\alpha}\sim\vct{\beta} \iff \vct{\alpha}-\vct{\beta}\in L_H
\]
to partition \(S\) into equivalence classes, and denote this partition by \(\mathcal P\), so that \(S=\bigsqcup_{E\in\mathcal P}E\).
For each \(E\in\mathcal P\), choose a representative \(\vct{\alpha}_E\in E\).
For every \(\vct{\alpha}\in E\) and \(\vct{h}\in H\), we have \(\vct{\alpha}-\vct{\alpha}_E\in L_H\) and hence \(\vct{h}^{\vct{\alpha}}=\vct{h}^{\vct{\alpha}_E}\).
Grouping terms by equivalence class gives
\[
 A_i(\vct{\eta}\vct{h})
 =\sum_{\vct{\alpha}\in S_i}c_{i,\vct{\alpha}}\vct{\eta}^{\vct{\alpha}}\vct{h}^{\vct{\alpha}}
 =\sum_{E\in\mathcal P}\Bigl(\sum_{\vct{\alpha}\in E\cap S_i}c_{i,\vct{\alpha}}\vct{\eta}^{\vct{\alpha}}\Bigr)\vct{h}^{\vct{\alpha}_E}.
\]
For each \(E\in\mathcal P\), define the character \(\chi_E:H\to\C^\times\) by \(\chi_E(\vct{h})=\vct{h}^{\vct{\alpha}_E}\).
For distinct classes \(E\ne E'\), we have \(\vct{\alpha}_E-\vct{\alpha}_{E'}\notin L_H\), so \(\chi_E\ne\chi_{E'}\) on \(H\).
By Dedekind's theorem on the linear independence of characters, the family \(\{\chi_E\}_{E\in\mathcal P}\) is linearly independent over \(\C\). It follows that \(\vct{\eta}H\subseteq Y\) if and only if
\begin{equation}\label{eq:character-sums}
 \sum_{\vct{\alpha}\in E\cap S_i}c_{i,\vct{\alpha}}\vct{\eta}^{\vct{\alpha}}=0
 \quad\text{for every }E\in\mathcal P\text{ and every }i.
\end{equation}
For fixed \(H\), equation~\eqref{eq:character-sums} is a finite system of Laurent polynomial equations in \(\vct{\eta}\) whose common zero set is precisely \(Z_H\), so \(Z_H\) is closed. Its \(H\)-invariance follows from the definition.

Let \(L\subseteq\Z^r\) be the saturation of the sublattice generated by all differences of vectors belonging to the same equivalence class in \(\mathcal P\).
Since \(L_H\) is saturated, we have \(L\subseteq L_H\), and hence \(H\subseteq H_L\).
The characters in each equivalence class still agree on \(H_L\), so for any \(\vct{\eta}\in Z_H\), equation~\eqref{eq:character-sums} implies \(\vct{\eta}H_L\subseteq Y\).
Moreover, if \(\dim H>0\), then \(\dim H_L\ge\dim H>0\).
Since the finite set \(S\) has only finitely many partitions, only finitely many positive-dimensional subtori \(H_L\) arise in this way. Denote them by \(H_1,\ldots,H_s\).
Then every coset \(\vct{\eta}H\subseteq Y\) with \(\dim H>0\) satisfies \(\vct{\eta}H\subseteq\vct{\eta}H_j\subseteq Y\) for some \(j\), whence \(Z_H\subseteq Z_{H_j}\) and \(Y^{\pos}=\bigcup_{j=1}^s Z_{H_j}\) is closed by~\eqref{eq:coset-locus}.
\end{proof}

Given a subtorus \(H\subseteq\Gm^r\) of dimension \(h\), take a \(\Z\)-basis \(\vct{\alpha}_1,\ldots,\vct{\alpha}_{r-h}\) of \(L_H\) as the rows of an integer matrix \(A_H\).
The corresponding characters define a quotient homomorphism \(\pi_H:\Gm^r\to\Gm^{r-h}\), \(\vct{\xi}\mapsto(\vct{\xi}^{\vct{\alpha}_1},\ldots,\vct{\xi}^{\vct{\alpha}_{r-h}})\). Write \(Y_H=\pi_H(Z_H)\).

\begin{lemma}\label{lem:quotient}
If \(\dim Y\le r-2\), \(h>0\), and \(Z_H\ne\varnothing\), then \(Y_H\) is closed and
\begin{equation}\label{eq:quotient-target}
 Z_H=\pi_H^{-1}(Y_H),\qquad \dim Y_H=\dim Z_H-h\le(r-h)-2.
\end{equation}
If \(\vct{q}\) satisfies~\eqref{eq:independence}, then \(A_H\vct{q}\) also satisfies~\eqref{eq:independence}, and
\(\pi_H\circ\PhiQ=\Phi_{A_H\vct{q}}\).
\end{lemma}
\begin{proof}
A basis of the saturated lattice \(L_H\) extends to a \(\Z\)-basis of \(\Z^r\). The group automorphism of \(\Gm^r\) determined by this basis takes \(H\) to
\(\{\vct{1}\}\times\Gm^h\) and \(\pi_H\) to the projection onto the first \(r-h\) coordinates.
Since \(Z_H\) is a closed \(H\)-invariant set, in these coordinates we have
\[
 Y_H=\{\vct{\eta}\in\Gm^{r-h}:(\vct{\eta},\vct{1})\in Z_H\},\qquad Z_H=Y_H\times\Gm^h.
\]
Thus \(Y_H\) is closed, and~\eqref{eq:quotient-target} follows from \(Z_H\subseteq Y\) and \(\dim Y\le r-2\).

For every nonzero \(\vct{\alpha}\in\Z^{r-h}\), the full row rank of \(A_H\) gives \(A_H^{\mathsf T}\vct{\alpha}\ne\vct{0}\).
Condition~\eqref{eq:independence} gives \(\vct{\alpha}\cdot(A_H\vct{q})=(A_H^{\mathsf T}\vct{\alpha})\cdot\vct{q}\notin\C\), so \(A_H\vct{q}\) satisfies~\eqref{eq:independence}.
Substituting \(\PhiQ\) into the coordinate characters of \(\pi_H\) gives \(\pi_H\circ\PhiQ=\Phi_{A_H\vct{q}}\).
\end{proof}

If \(Z_H\ne\varnothing\), equation~\eqref{eq:quotient-target} gives \(0\le\dim Y_H\le(r-h)-2\), so \(2\le r-h<r\).
In Section~\ref{subsec:construction}, iterating this quotient step starting from \(Y=W(V)\) therefore strictly decreases the torus dimension while keeping it at least \(2\), so the recursion terminates after finitely many steps.

\section{Fibers of the phase map}\label{sec:proofs}
\subsection{Uniform fiber bounds}\label{subsec:arithmetic}

Throughout this subsection and Section~\ref{subsec:integer-fibers}, assume that \(r\ge2\) and that \(\vct{q}\in\C[z]^r\) satisfies~\eqref{eq:independence}. Write
\[
 C_{\vct{q}}=\overline{\vct{q}(\C)}^{\Zar}\subseteq\A^r_\C,\qquad
 D_{\vct{q}}=\deg\overline{C_{\vct{q}}}^{\,\PP^r},
\]
where \(D_{\vct{q}}\) is the degree of the projective closure~\cite[Chapter~I, \S7]{Hartshorne}.
By~\eqref{eq:independence}, each coordinate \(q_j\) is nonconstant, so \(\C[z]\) is finite over \(\C[q_j]\) and hence over \(\C[q_1,\ldots,q_r]\).
Thus \(C_{\vct{q}}\) is an irreducible affine curve and \(\vct{q}:\A^1_\C\to C_{\vct{q}}\) is a finite morphism.
In particular, its image is closed, so \(\vct{q}(\C)=C_{\vct{q}}(\C)\), and every fiber is contained in a fiber of \(q_j\) and therefore has at most \(\deg q_j\le d\) points.

A closed set \(C\subseteq\A^r_\C\) is \emph{defined over \(\Q\)} if its ideal \(I(C)\) is generated in \(\C[X_1,\ldots,X_r]\) by polynomials in \(\Q[X_1,\ldots,X_r]\)
(equivalently, if \(C\) is obtained by base change from a reduced closed subscheme over \(\Q\)~\cite[Chapter~II, \S3]{Hartshorne}).

\begin{lemma}\label{lem:nonrational-curve}
Let \(C\subseteq\A^r_\C\) be an irreducible curve of projective degree \(D\). If \(C\) is not defined over \(\Q\), then \(\#(C\cap\Q^r)\le D^2\).
\end{lemma}
\begin{proof}
The fixed field of \(\operatorname{Aut}(\C/\Q)\) is \(\Q\).
Since \(C\) is not defined over \(\Q\), uniqueness of the reduced Gr\"obner basis of an ideal~\cite[Chapter~2]{CLO} implies that some \(\omega\in\operatorname{Aut}(\C/\Q)\) satisfies \(\omega(C)\ne C\).
Indeed, otherwise every coefficient of the reduced Gr\"obner basis of \(I(C)\) would be fixed by \(\operatorname{Aut}(\C/\Q)\) and hence would be rational.
Every point of \(C\cap\Q^r\) is fixed by \(\omega\) and therefore belongs to \(C\cap\omega(C)\).
The projective closures of the distinct irreducible curves \(C\) and \(\omega(C)\) both have degree \(D\), since field automorphisms preserve the Hilbert polynomial. They have no common component.
B\'ezout's inequality~\cite[Example~8.4.7]{Fulton} therefore gives \(\#(C\cap\Q^r)\le\#(C\cap\omega(C))\le D^2\).
\end{proof}

For each \(\vct{\beta}\in\Gm^r\), choose \(\vct{\lambda}\in\C^r\) such that \(e^{2\pi\ii\vct{\lambda}}=\vct{\beta}\), with exponentiation taken coordinatewise.
Any two such choices differ by an element of \(\Z^r\), and integer translations preserve the rationality of defining equations, so the condition that \(C_{\vct{q}}-\vct{\lambda}\) is defined over \(\Q\) depends only on \(\vct{\beta}\).
Let \(\mathcal B(\vct{q})\subseteq\Gm^r\) be the set of points \(\vct{\beta}=e^{2\pi\ii\vct{\lambda}}\) for which \(C_{\vct{q}}-\vct{\lambda}\) is defined over \(\Q\).
The complex exponential map \(u\mapsto e^{2\pi\ii u}\) has kernel \(\Z\), so
\begin{equation}\label{eq:point-return}
 \PhiQ(z)=\vct{\beta}\quad\Longleftrightarrow\quad \vct{q}(z)-\vct{\lambda}\in\Z^r.
\end{equation}
Translation preserves projective degree. If \(\vct{\beta}\notin\mathcal B(\vct{q})\), Lemma~\ref{lem:nonrational-curve} gives
\(\#((C_{\vct{q}}-\vct{\lambda})\cap\Z^r)\le D_{\vct{q}}^2\). Each integer point has at most \(d\) preimages under \(\vct{q}-\vct{\lambda}\), and therefore
\begin{equation}\label{eq:nonarithmetic-bound}
 \#\PhiQ^{-1}(\vct{\beta})\le dD_{\vct{q}}^2
 \qquad(\vct{\beta}\notin\mathcal B(\vct{q})).
\end{equation}

If some translate \(C_{\vct{q}}-\vct{\lambda}_0\) is defined over \(\Q\), fix such a \(\vct{\lambda}_0\) and write \(\vct{\beta}_0=e^{2\pi\ii\vct{\lambda}_0}\).
Let \(\mu_\infty\) denote the multiplicative group of all roots of unity.

\begin{lemma}\label{lem:translations}
If \(C_{\vct{q}}-\vct{\lambda}_0\) is defined over \(\Q\), then
\begin{equation}\label{eq:rational-translate}
 C_{\vct{q}}-\vct{\lambda}\text{ is defined over }\Q
 \quad\Longleftrightarrow\quad \vct{\lambda}-\vct{\lambda}_0\in\Q^r.
\end{equation}
In this case, \(\mathcal B(\vct{q})=\vct{\beta}_0\mu_\infty^r\).
\end{lemma}
\begin{proof}
If \(C_{\vct{q}}\) were an affine line with a translate defined over \(\Q\), then its direction would be spanned by some nonzero vector \(\vct{v}\in\Q^r\).
Since \(r\ge2\), there would be a nonzero integer vector \(\vct{\alpha}\in\Z^r\) with \(\vct{\alpha}\cdot\vct{v}=0\).
It would follow that \(\vct{\alpha}\cdot\vct{q}\) is constant, contrary to~\eqref{eq:independence}. Thus, under this hypothesis, \(C_{\vct{q}}\) cannot be a line.

Let \(C_0=C_{\vct{q}}-\vct{\lambda}_0\) be defined over \(\Q\). Suppose that \(\vct{v}\in\C^r\) satisfies \(C_0+\vct{v}=C_0\) and \(\vct{v}\ne\vct{0}\).
Then for each \(\vct{a}\in C_0\) we have \(\vct{a}+\Z\vct{v}\subseteq C_0\). Every defining polynomial of \(C_0\) has infinitely many zeros on the line \(\vct{a}+\C\vct{v}\) and hence vanishes identically there.
Thus \(\vct{a}+\C\vct{v}\subseteq C_0\). Since \(C_0\) is irreducible and \(\dim C_0=1\), it follows that \(C_0=\vct{a}+\C\vct{v}\), contrary to the preceding paragraph. Hence \(\vct{v}=\vct{0}\).

Write \(\vct{\chi}=\vct{\lambda}-\vct{\lambda}_0\). If \(C_0-\vct{\chi}\) is defined over \(\Q\), then for every \(\omega\in\operatorname{Aut}(\C/\Q)\) we have
\(C_0-\omega(\vct{\chi})=\omega(C_0-\vct{\chi})=C_0-\vct{\chi}\), or equivalently \(C_0+(\vct{\chi}-\omega(\vct{\chi}))=C_0\).
The preceding paragraph gives \(\omega(\vct{\chi})=\vct{\chi}\), so \(\vct{\chi}\in\Q^r\).
Conversely, if \(\vct{\chi}\in\Q^r\), replacing \(\vct{X}\) by \(\vct{X}+\vct{\chi}\) in the rational defining equations for \(C_0\) gives rational defining equations for \(C_0-\vct{\chi}\). This proves~\eqref{eq:rational-translate}.
Finally, \(e^{2\pi\ii\vct{\chi}}\in\mu_\infty^r\) if and only if \(\vct{\chi}\in\Q^r\), so \(\mathcal B(\vct{q})=\vct{\beta}_0\mu_\infty^r\).
\end{proof}

By Lemma~\ref{lem:translations}, torsion points control the intersection \(Y\cap\mathcal B(\vct{q})\) for any closed set \(Y\subseteq\Gm^r\).
For the torsion subgroup \(\mu_\infty^r\subseteq\Gm^r\), Laurent's Mordell--Lang theorem for algebraic tori~\cite[p.~307, Theorem~2]{Laurent} gives
\begin{equation}\label{eq:laurent-torsion}
 \overline{Y\cap\mu_\infty^r}^{\,\Zar}
 =\bigcup_{\ell=1}^{m}\vct{\zeta}_\ell H_\ell,
 \qquad \vct{\zeta}_\ell H_\ell\subseteq Y,
\end{equation}
where each \(H_\ell\) is a subtorus and each \(\vct{\zeta}_\ell\in\mu_\infty^r\) is a torsion point.
Set \(\mathcal B(Y,\vct{q})=Y^{\cf}\cap\mathcal B(\vct{q})\).

\begin{proposition}\label{prop:finite-arithmetic-targets}
For every Zariski closed set \(Y\subseteq\Gm^r\), the set \(\mathcal B(Y,\vct{q})\) is finite, and for every \(\vct{\beta}\in Y^{\cf}\setminus\mathcal B(Y,\vct{q})\), the fiber \(\PhiQ^{-1}(\vct{\beta})\) satisfies~\eqref{eq:nonarithmetic-bound}.
\end{proposition}
\begin{proof}
If \(\mathcal B(\vct{q})=\varnothing\), then \(\mathcal B(Y,\vct{q})=\varnothing\).
Otherwise, Lemma~\ref{lem:translations} gives \(\mathcal B(\vct{q})=\vct{\beta}_0\mu_\infty^r\).
Applying~\eqref{eq:laurent-torsion} to the closed set \(\vct{\beta}_0^{-1}Y\) gives finitely many torsion cosets \(\vct{\zeta}_\ell H_\ell\subseteq\vct{\beta}_0^{-1}Y\) covering \(\vct{\beta}_0^{-1}Y\cap\mu_\infty^r\).
If \(\dim H_\ell>0\), then \(\vct{\beta}_0\vct{\zeta}_\ell H_\ell\subseteq Y^{\pos}\), which is disjoint from \(Y^{\cf}\). It follows that
\[
 \mathcal B(Y,\vct{q})\subseteq\{\vct{\beta}_0\vct{\zeta}_\ell:\dim H_\ell=0\},
\]
so \(\mathcal B(Y,\vct{q})\) is finite. For \(\vct{\beta}\in Y^{\cf}\setminus\mathcal B(Y,\vct{q})\), we have \(\vct{\beta}\notin\mathcal B(\vct{q})\), so~\eqref{eq:nonarithmetic-bound} gives \(\#\PhiQ^{-1}(\vct{\beta})\le dD_{\vct{q}}^2\).
\end{proof}

\subsection{Fibers over \texorpdfstring{\(\mathcal B(\vct{q})\)}{B(q)}}\label{subsec:integer-fibers}

Let \(\vct{\beta}\in\mathcal B(\vct{q})\), and choose \(\vct{\lambda}\in\C^r\) such that \(e^{2\pi\ii\vct{\lambda}}=\vct{\beta}\).
Then \(C_{\vct{q}}-\vct{\lambda}\) is defined over \(\Q\). Let \(C\) denote its reduced model over \(\Q\), so that \(C_\C=C_{\vct{q}}-\vct{\lambda}\).
We first parametrize the normalization of \(C\) over \(\Q\), and then use~\eqref{eq:point-return} to determine which parameter values yield integer points.

\begin{lemma}\label{lem:rational-normalization}
There are a polynomial map \(\vct{\gamma}:\A^1_\Q\to C\) giving the normalization of \(C\) and a nonconstant polynomial \(P\in\C[z]\) such that
\begin{equation}\label{eq:normalization-factor}
 \vct{q}(z)-\vct{\lambda}=\vct{\gamma}\bigl(P(z)\bigr).
\end{equation}
\end{lemma}
\begin{proof}
Since \(C_\C\) is an integral curve, \(C\) is geometrically integral. Let \(\nu:C^\nu\to C\) be its normalization and \(X\) the smooth projective completion of \(C^\nu\).
Since \(\Q\) is perfect, \(\nu\) is a finite birational morphism, \(C^\nu\) is smooth, and \(\nu_\C\) gives the normalization of \(C_\C\). Moreover, \(\nu\) is an isomorphism over the smooth locus of \(C\)~\cite[Tags 0BXR, 035E, and 0C3N]{Stacks}.

By the universal property of normalization, the polynomial map \(\vct{q}-\vct{\lambda}:\A^1_\C\to C_\C\) lifts to a morphism \(\rho:\A^1_\C\to C^\nu_\C\),
which extends to a nonconstant surjective morphism \(\pi:\PP^1_\C\to X_\C\) of projective curves.
The Riemann--Hurwitz formula~\cite[Chapter~IV, \S2]{Hartshorne} (or L\"uroth's theorem) shows that \(X_\C\) has genus zero, so \(g(X)=0\).
Since \(\pi(\C)\subseteq C^\nu(\C)\), the complement \(X(\C)\setminus C^\nu(\C)\) can contain only the point \(\pi(\infty)\).
For any nonconstant coordinate \(q_j\), the corresponding coordinate function pulls back to \(q_j-\lambda_j\), which has a pole at \(\infty\).
Thus \(\pi(\infty)\notin C^\nu(\C)\), so \(X\setminus C^\nu\) consists of exactly one geometric point \(x_\infty\).
Since this complement is defined over the characteristic-zero field \(\Q\), we have \(x_\infty\in X(\Q)\).

A smooth, geometrically integral projective curve of genus zero with a \(\Q\)-rational point is isomorphic to \(\PP^1_\Q\)~\cite[Tag 0C6U]{Stacks}.
Choose a \(\Q\)-isomorphism taking \(x_\infty\) to \(\infty\), and denote the corresponding affine coordinate by \(u\).
Then \(C^\nu=\A^1_\Q\), and \(\nu\) is given by a polynomial map \(\vct{\gamma}(u)\in\Q[u]^r\).
The morphism \(u\circ\rho:\A^1_\C\to\A^1_\C\) is nonconstant and hence given by a nonconstant polynomial \(P(z)\in\C[z]\).
Identity~\eqref{eq:normalization-factor} follows from \(\nu_\C\circ\rho=\vct{q}-\vct{\lambda}\).
\end{proof}

By~\eqref{eq:normalization-factor}, finding \(\PhiQ^{-1}(\vct{\beta})\) amounts to finding the parameters \(u\) for which \(\vct{\gamma}(u)\in\Z^r\) and then taking their preimage under \(P\).

\begin{proposition}\label{prop:arithmetic-fiber}
If \(\vct{\beta}\in\mathcal B(\vct{q})\), then there exist a finite set \(E_{\vct{\beta}}\subseteq\C\) and a finite (possibly empty) family of polynomials
\(\{Q_{\vct{\beta},a}\}_{a\in J}\) in \(\C[z]\) with \(1\le\deg Q_{\vct{\beta},a}\le\lfloor d/r\rfloor\) such that
\begin{equation}\label{eq:arithmetic-fiber}
 \PhiQ^{-1}(\vct{\beta})=E_{\vct{\beta}}\sqcup\left(\bigsqcup_{a\in J}Q_{\vct{\beta},a}^{-1}(\Z)\right).
\end{equation}
\end{proposition}
\begin{proof}
By~\eqref{eq:point-return} and~\eqref{eq:normalization-factor},
\(\PhiQ^{-1}(\vct{\beta})=P^{-1}(\{u\in\C:\vct{\gamma}(u)\in\Z^r\})\).
If \(\vct{\gamma}(u)\) is a smooth integer point of \(C\), then the normalization has a local inverse defined over \(\Q\) at that point, so \(u\in\Q\).

Since \(q_1-\lambda_1=\gamma_1(P)\) is nonconstant, \(\gamma_1\) is nonconstant. Choose a positive integer \(L_0\) such that \(L_0\gamma_1(T)\in\Z[T]\), and let \(L\) be the absolute value of the leading coefficient of this polynomial.
If a reduced fraction \(u=p/c\) with \(c>0\) satisfies \(\gamma_1(u)=n\in\Z\), then \(u\) is a root of the integer polynomial \(L_0\gamma_1(T)-L_0 n\).
The rational root theorem gives \(c\mid L\), or equivalently \(Lu\in\Z\).
Choose a positive integer \(M\) such that \(B_j(T)=M\gamma_j(T/L)\in\Z[T]\) for every \(1\le j\le r\), and set
\[
 J=\{a\in\{0,\ldots,M-1\}:B_j(a)\equiv0\pmod M\ (1\le j\le r)\}.
\]
An integer \(k\) satisfies \(\vct{\gamma}(k/L)\in\Z^r\) if and only if \(k\bmod M\in J\). It follows that
\begin{equation}\label{eq:rational-parameters}
 \{u\in\Q:\vct{\gamma}(u)\in\Z^r\}=\bigsqcup_{a\in J}\frac{a+M\Z}{L}.
\end{equation}
For each \(a\in J\), set
\begin{equation}\label{eq:integer-value-polynomials}
 Q_{\vct{\beta},a}(z)=\frac{LP(z)-a}{M}.
\end{equation}
Preimages of distinct residue classes under \(P\) are pairwise disjoint. By~\eqref{eq:rational-parameters},
\(\bigsqcup_{a\in J}Q_{\vct{\beta},a}^{-1}(\Z)\) is precisely the preimage of \(\{u\in\Q:\vct{\gamma}(u)\in\Z^r\}\) under \(P\).

On the other hand, if a parameter \(u\in\C\setminus\Q\) satisfies \(\vct{\gamma}(u)\in\Z^r\), then necessarily \(\vct{\gamma}(u)\in\Sing(C)\). The complementary set in~\eqref{eq:arithmetic-fiber} is therefore
\[
 E_{\vct{\beta}}=P^{-1}\bigl(\{u\in\C\setminus\Q:\vct{\gamma}(u)\in\Sing(C)\cap\Z^r\}\bigr).
\]
Since \(\Sing(C)\) is finite and both the normalization \(\vct{\gamma}\) and the nonconstant polynomial \(P\) have finite fibers, \(E_{\vct{\beta}}\) is finite.

Finally, set \(m=\max_j\deg\gamma_j\). If the classes of \(\gamma_1,\ldots,\gamma_r\) were linearly dependent in \(\Q[u]/\Q\),
clearing denominators would give a nonzero integer vector \(\vct{\alpha}\in\Z^r\) such that \(\vct{\alpha}\cdot\vct{\gamma}\) is constant. Substituting \(u=P(z)\) would then contradict~\eqref{eq:independence}.
Consequently, \(r\le\dim_\Q(\Q[u]_{\le m}/\Q)=m\). By~\eqref{eq:normalization-factor}, we have \(d=m\deg P\), so
\begin{equation}\label{eq:arithmetic-degree}
 \deg Q_{\vct{\beta},a}=\deg P\le\left\lfloor\frac{d}{r}\right\rfloor\qquad(a\in J). \qedhere
\end{equation}
\end{proof}

\subsection{Recursion through quotient tori}\label{subsec:construction}

Fix a closed set \(V_{(1)}\subseteq\A^1\times\Gm^r\) with \(\dim V_{(1)}\le r-1\) and a phase vector \(\vct{q}_{(1)}\in\C[z]^r\) satisfying~\eqref{eq:independence}.
We recursively construct a subset \(\mathcal R(V_{(1)},\vct{q}_{(1)})\) of \(\Psi_{\vct{q}_{(1)}}^{-1}(V_{(1)})\) and denote its complement by
\(S(V_{(1)},\vct{q}_{(1)})=\Psi_{\vct{q}_{(1)}}^{-1}(V_{(1)})\setminus\mathcal R(V_{(1)},\vct{q}_{(1)})\).
If \(V_{(1)}=\varnothing\) or \(r\le1\), we set \(\mathcal R(V_{(1)},\vct{q}_{(1)})=\Psi_{\vct{q}_{(1)}}^{-1}(V_{(1)})\) (the preimage is then empty or finite) and \(S(V_{(1)},\vct{q}_{(1)})=\varnothing\).

For the rest of the construction, assume that \(r\ge2\) and \(V_{(1)}\ne\varnothing\), and set \(r_{(1)}=r\). We inductively define a family of pairs \((V_{\vct{\kappa}},\vct{q}_{\vct{\kappa}})\), indexed by tuples \(\vct{\kappa}=(1,j_1,\ldots,j_n)\), such that \(r_{\vct{\kappa}}\ge2\), \(\dim V_{\vct{\kappa}}\le r_{\vct{\kappa}}-1\), and \(\vct{q}_{\vct{\kappa}}\) satisfies~\eqref{eq:independence}.
Given a pair \((V_{\vct{\kappa}},\vct{q}_{\vct{\kappa}})\) already defined, write \(W_{\vct{\kappa}}=W(V_{\vct{\kappa}})\). By Lemma~\ref{lem:coefficient-target-dimension}, we have \(\dim W_{\vct{\kappa}}\le r_{\vct{\kappa}}-2\).
By Lemma~\ref{lem:directions}, choose positive-dimensional subtori \(H_{(\vct{\kappa},j)}\subseteq\Gm^{r_{\vct{\kappa}}}\), indexed by \(1\le j\le s_{\vct{\kappa}}\), such that
\[
 W_{\vct{\kappa}}^{\pos}=\bigcup_{j=1}^{s_{\vct{\kappa}}} Z_{H_{(\vct{\kappa},j)}},\qquad
 Z_{H_{(\vct{\kappa},j)}}=\{\vct{\xi}\in\Gm^{r_{\vct{\kappa}}}:\vct{\xi}H_{(\vct{\kappa},j)}\subseteq W_{\vct{\kappa}}\}\ne\varnothing
\]
(when \(W_{\vct{\kappa}}^{\pos}=\varnothing\), take \(s_{\vct{\kappa}}=0\)).
For each \(1\le j\le s_{\vct{\kappa}}\), write \(H=H_{(\vct{\kappa},j)}\), take the quotient homomorphism \(\pi_H\) and the character matrix \(A_H\) from Lemma~\ref{lem:quotient}, and set
\begin{align}
 r_{(\vct{\kappa},j)}&=r_{\vct{\kappa}}-\dim H,&
 W_H&=\pi_H(Z_H),\label{eq:child-rank-and-quotient}\\
 \vct{q}_{(\vct{\kappa},j)}&=A_H\vct{q}_{\vct{\kappa}},&
 V_{(\vct{\kappa},j)}&=\A^1\times W_H\subseteq\A^1\times\Gm^{r_{(\vct{\kappa},j)}}.\label{eq:child-phases-and-target}
\end{align}
By Lemma~\ref{lem:quotient}, the phase vector \(\vct{q}_{(\vct{\kappa},j)}\) still satisfies~\eqref{eq:independence} and \(W_H\) is closed. Moreover,
\(\A^1\times Z_H\subseteq\A^1\times W_{\vct{\kappa}}\subseteq V_{\vct{\kappa}}\) and \(\dim W_H=\dim Z_H-\dim H\) give
\begin{equation}\label{eq:child-dimension}
 1\le\dim V_{(\vct{\kappa},j)}=1+\dim W_H\le\dim V_{\vct{\kappa}}-\dim H\le r_{(\vct{\kappa},j)}-1,
\end{equation}
so \(2\le r_{(\vct{\kappa},j)}<r_{\vct{\kappa}}\).
Since \(s_{\vct{\kappa}}\) is finite at each step and \(r_{\vct{\kappa}}\) strictly decreases, the construction terminates after finitely many steps, yielding a finite index set \(A\) containing \((1)\). By~\eqref{eq:child-phases-and-target}, we have \(U(V_{\vct{\kappa}})=\varnothing\) for every \(\vct{\kappa}\in A\setminus\{(1)\}\).

Equations~\eqref{eq:quotient-target} and~\eqref{eq:child-phases-and-target} give, for every \((\vct{\kappa},j)\in A\),
\begin{equation}\label{eq:child-return}
 \Psi_{\vct{q}_{(\vct{\kappa},j)}}^{-1}(V_{(\vct{\kappa},j)})
 =\Phi_{\vct{q}_{\vct{\kappa}}}^{-1}(Z_{H_{(\vct{\kappa},j)}})
 \subseteq\Phi_{\vct{q}_{\vct{\kappa}}}^{-1}(W_{\vct{\kappa}})
 \subseteq\Psi_{\vct{q}_{\vct{\kappa}}}^{-1}(V_{\vct{\kappa}}).
\end{equation}
Define the union of the selected fibers by
\begin{equation}\label{eq:regular-return-set}
 \mathcal R(V_{(1)},\vct{q}_{(1)})
 =\bigcup_{\vct{\kappa}\in A}\ \bigsqcup_{\vct{\beta}\in\mathcal B(W_{\vct{\kappa}},\vct{q}_{\vct{\kappa}})}
  \Phi_{\vct{q}_{\vct{\kappa}}}^{-1}(\vct{\beta}).
\end{equation}
Applying~\eqref{eq:child-return} successively shows that every fiber in~\eqref{eq:regular-return-set} satisfies
\begin{equation}\label{eq:regular-fiber-inclusion}
 \Phi_{\vct{q}_{\vct{\kappa}}}^{-1}(\vct{\beta})
 \subseteq\Phi_{\vct{q}_{\vct{\kappa}}}^{-1}(W_{\vct{\kappa}})
 \subseteq\Psi_{\vct{q}_{\vct{\kappa}}}^{-1}(V_{\vct{\kappa}})
 \subseteq\Psi_{\vct{q}_{(1)}}^{-1}(V_{(1)}),
\end{equation}
and hence \(\mathcal R(V_{(1)},\vct{q}_{(1)})\subseteq\Psi_{\vct{q}_{(1)}}^{-1}(V_{(1)})\).

The following proposition gives the resulting decomposition of \(\mathcal R(V_{(1)},\vct{q}_{(1)})\) and a covering of \(S(V_{(1)},\vct{q}_{(1)})\) used in Sections~\ref{sec:incidence}--\ref{sec:schanuel}.

\begin{proposition}\label{prop:reg-decomp}
Assume the hypotheses above, with \(r\ge2\) and \(V_{(1)}\ne\varnothing\), and write \(d=\max_i\deg q_{(1),i}\). Then the following hold.
\begin{enumerate}
 \item There exist a finite set \(E_0\subseteq\Psi_{\vct{q}_{(1)}}^{-1}(V_{(1)})\) and a finite (possibly empty) family of polynomials
       \(Q_1,\ldots,Q_m\in\C[z]\) with \(1\le\deg Q_j\le\lfloor d/2\rfloor\) such that
       \begin{equation}\label{eq:regular-decomposition}
        \mathcal R(V_{(1)},\vct{q}_{(1)})=E_0\sqcup\left(\bigcup_{j=1}^{m}Q_j^{-1}(\Z)\right)
        \subseteq\Phi_{\vct{q}_{(1)}}^{-1}(W_{(1)}).
       \end{equation}
 \item For each \(\vct{\kappa}\in A\), write \(Y_{\vct{\kappa}}=W_{\vct{\kappa}}^{\cf}\setminus\mathcal B(W_{\vct{\kappa}},\vct{q}_{\vct{\kappa}})\). Then
       \begin{equation}\label{eq:irregular-cover}
        S(V_{(1)},\vct{q}_{(1)})\subseteq\bigcup_{\vct{\kappa}\in A}
        \Bigl(\Psi_{\vct{q}_{\vct{\kappa}}}^{-1}\bigl(U(V_{\vct{\kappa}})\bigr)
              \sqcup\Phi_{\vct{q}_{\vct{\kappa}}}^{-1}(Y_{\vct{\kappa}})\Bigr).
       \end{equation}
    (By~\eqref{eq:child-phases-and-target}, we have \(U(V_{\vct{\kappa}})=\varnothing\) for every \(\vct{\kappa}\in A\setminus\{(1)\}\).)   
\end{enumerate}
\end{proposition}
\begin{proof}
(i) For \(\vct{\kappa}\in A\), write \(d_{\vct{\kappa}}=\max_i\deg q_{\vct{\kappa},i}\). Equation~\eqref{eq:child-phases-and-target} gives
\(d_{(\vct{\kappa},j)}\le d_{\vct{\kappa}}\), so \(d_{\vct{\kappa}}\le d\).
By Proposition~\ref{prop:finite-arithmetic-targets} and the finiteness of \(A\), the set
\(\mathcal J=\{(\vct{\kappa},\vct{\beta}):\vct{\kappa}\in A,\ \vct{\beta}\in\mathcal B(W_{\vct{\kappa}},\vct{q}_{\vct{\kappa}})\}\) is finite.
For each \((\vct{\kappa},\vct{\beta})\in\mathcal J\), we have \(r_{\vct{\kappa}}\ge2\), so Proposition~\ref{prop:arithmetic-fiber} gives a finite set
\(E_{\vct{\kappa},\vct{\beta}}\) and finitely many polynomials \(\{Q_{\vct{\kappa},\vct{\beta},a}\}_{a\in J_{\vct{\kappa},\vct{\beta}}}\) satisfying
\[
 \Phi_{\vct{q}_{\vct{\kappa}}}^{-1}(\vct{\beta})
 =E_{\vct{\kappa},\vct{\beta}}\sqcup\left(\bigsqcup_{a\in J_{\vct{\kappa},\vct{\beta}}}Q_{\vct{\kappa},\vct{\beta},a}^{-1}(\Z)\right),
 \qquad 1\le\deg Q_{\vct{\kappa},\vct{\beta},a}\le\lfloor d_{\vct{\kappa}}/r_{\vct{\kappa}}\rfloor\le\lfloor d/2\rfloor.
\]
List all the polynomials \(\{Q_{\vct{\kappa},\vct{\beta},a}\}\) as \(Q_1,\ldots,Q_m\). With
\[
 E_0=\Bigl(\bigcup_{(\vct{\kappa},\vct{\beta})\in\mathcal J}E_{\vct{\kappa},\vct{\beta}}\Bigr)
      \setminus\bigcup_{j=1}^{m}Q_j^{-1}(\Z),
\]
equation~\eqref{eq:regular-return-set} gives \(\mathcal R(V_{(1)},\vct{q}_{(1)})=E_0\sqcup\left(\bigcup_{j=1}^{m}Q_j^{-1}(\Z)\right)\).
For \(\vct{\kappa}=(1)\), we have \(\vct{\beta}\in W_{(1)}\). For \(\vct{\kappa}\ne(1)\), let \((1,j)\) denote the first two entries of \(\vct{\kappa}\).
Applying~\eqref{eq:child-return} successively gives
\[
 \Phi_{\vct{q}_{\vct{\kappa}}}^{-1}(\vct{\beta})
 \subseteq\Psi_{\vct{q}_{(1,j)}}^{-1}(V_{(1,j)})
 =\Phi_{\vct{q}_{(1)}}^{-1}(Z_{H_{(1,j)}})
 \subseteq\Phi_{\vct{q}_{(1)}}^{-1}(W_{(1)}),
\]
so \(\mathcal R(V_{(1)},\vct{q}_{(1)})\subseteq\Phi_{\vct{q}_{(1)}}^{-1}(W_{(1)})\), which proves~\eqref{eq:regular-decomposition}.

(ii) Take \(z\in S(V_{(1)},\vct{q}_{(1)})\). Among the indices \(\vct{\kappa}\in A\) satisfying \(z\in\Psi_{\vct{q}_{\vct{\kappa}}}^{-1}(V_{\vct{\kappa}})\),
choose one of maximal path length. Such an index exists because \((1)\) satisfies the condition and \(A\) is finite.
If \(\Psi_{\vct{q}_{\vct{\kappa}}}(z)\in U(V_{\vct{\kappa}})\), then \(z\) belongs to the right-hand side of~\eqref{eq:irregular-cover}.
Otherwise, \eqref{eq:mixed-target-split} gives \(\vct{\xi}=\Phi_{\vct{q}_{\vct{\kappa}}}(z)\in W_{\vct{\kappa}}\).
If \(\vct{\xi}\in W_{\vct{\kappa}}^{\pos}\), there is a successor \((\vct{\kappa},j)\) such that \(\vct{\xi}\in Z_{H_{(\vct{\kappa},j)}}\).
Equation~\eqref{eq:child-return} then gives \(z\in\Psi_{\vct{q}_{(\vct{\kappa},j)}}^{-1}(V_{(\vct{\kappa},j)})\), contrary to the maximal length of \(\vct{\kappa}\).
Thus \(\vct{\xi}\in W_{\vct{\kappa}}^{\cf}\). By~\eqref{eq:regular-return-set} and \(z\notin\mathcal R(V_{(1)},\vct{q}_{(1)})\), we have
\(\vct{\xi}\notin\mathcal B(W_{\vct{\kappa}},\vct{q}_{\vct{\kappa}})\), that is, \(\vct{\xi}\in Y_{\vct{\kappa}}\). This proves~\eqref{eq:irregular-cover}.
\end{proof}

\section{Pfaffian geometry and definable branches}\label{sec:incidence}

By~\eqref{eq:irregular-cover}, counting points of \(S(V,\vct{q})\) in a disk \(|z|\le R\) reduces to bounding preimages of constructible subsets of \(\A^1\times\Gm^r\). In this section we encode these points in a restricted sub-Pfaffian incidence set and establish the regularity properties needed in Section~\ref{sec:ax}.

\subsection{Definitions and quantitative results}\label{subsec:inputs}

We use standard terminology from semialgebraic and Nash geometry~\cite[Chapters~2, 8, and~9]{BCR}. A subset of
\(\R^n\) defined by a finite Boolean combination of real polynomial equations and strict inequalities is
\emph{semialgebraic}. A map is \emph{semialgebraic} if its graph is semialgebraic. A \emph{Nash manifold} is a real
analytic semialgebraic embedded submanifold without boundary. A \emph{Nash function} on an open semialgebraic set
is a real analytic semialgebraic function. A \emph{Nash map} between Nash manifolds is a real analytic
semialgebraic map, and a bijective Nash map whose inverse is also Nash is a \emph{Nash diffeomorphism}. Let \(M\) be
a \(k\)-dimensional Nash manifold. A Nash diffeomorphism \(\varphi:V\to\Omega\) from a relatively open semialgebraic
subset \(V\subseteq M\) onto an open semialgebraic set \(\Omega\subseteq\R^k\) is a \emph{Nash chart} on \(M\). By the
finite Nash stratification theorem~\cite[Section~9.1]{BCR}, any semialgebraic set \(S\) admits a finite partition
into connected Nash submanifolds compatible with any prescribed finite collection of its semialgebraic subsets.

\begin{lemma}\label{rem:nash-complexification}
Let \(\varphi:V\to\Omega\) be a Nash chart on a Nash manifold \(M\), let \(H:V\to\R^m\) be a Nash map, and let \(\vct{\sigma}:J\to\Omega\) be an affine map on an open interval \(J\).
Then the holomorphic extension of each component of \(g=H\circ\varphi^{-1}\circ\vct{\sigma}\) at any \(s_0\in J\) has germ algebraic over \(\C(s)\).
\end{lemma}
\begin{proof}
Every Nash function on a nonempty open semialgebraic subset of \(\R^k\) is algebraic over the polynomial ring~\cite[Section~8.1]{BCR}.
Since each component \(g_j\) of \(g\) is a Nash function of one variable, it satisfies a nonzero polynomial equation \(P_j(s,g_j(s))=0\) with \(P_j\in\R[s,Y]\).
By the identity theorem, the holomorphic extension of \(g_j\) at \(s_0\) satisfies the same equation.
\end{proof}

We recall the notation for complexity in restricted Pfaffian geometry~\cite[Section~1.1, Definitions~1--3]{BV}.
Write \(I=[0,1]\). Let \(U\subseteq\R^n\) be an open box containing \(I^n\). A tuple of real analytic functions
\((f_1,\ldots,f_\ell)\) is a \emph{Pfaffian chain} on \(U\) of length \(\ell\) and differential degree at most \(\delta\)
if each partial derivative \(\partial f_i/\partial\xi_j\) is a real polynomial in \((\vct{\xi},f_1,\ldots,f_i)\) of
degree at most \(\delta\). We allow the empty chain (\(\ell=0\)). A \emph{Pfaffian function} in this chain is a
function of the form \(g(\vct{\xi})=B(\vct{\xi},f_1(\vct{\xi}),\ldots,f_\ell(\vct{\xi}))\), where
\(B\in\R[X_1,\ldots,X_n,Y_1,\ldots,Y_\ell]\). A \emph{restricted semi-Pfaffian set} is a set
\(X=\{\vct{\xi}\in I^n:\Phi(\vct{\xi})\}\) defined in \(I^n\) by a Boolean combination \(\Phi\) of finitely many
conditions \(g=0\) and \(g>0\) on functions in the chain. This description, together with the chain and the polynomial
expressions, is a \emph{semi-Pfaffian presentation} \(\mathcal P\) of \(X\). Its image under a coordinate projection
\(\pi:I^n\to I^m\) is a \emph{restricted sub-Pfaffian set}.

For a semi-Pfaffian presentation \(\mathcal P\), let \(B_1,\ldots,B_s\) be the polynomials in its successive atomic
conditions. Set \(d(B)=\max\{1,\deg B\}\), assigning the value \(1\) also to the zero polynomial. The \emph{ordinary
format} and the \emph{ordinary degree} of \(\mathcal P\) are \(\mathcal F(\mathcal P)=n\) and
\(D(\mathcal P)=\sum_{\nu=1}^s d(B_\nu)\), respectively, with repeated conditions counted each time they occur.
Suppose that \(X_j\subseteq I^{n_j}\) has a semi-Pfaffian presentation \(\mathcal P_j\), that \(C_j\) is a connected
component of \(X_j\), and that \(\pi_j:I^{n_j}\to I^n\) is a coordinate projection. We call
\begin{equation}\label{eq:star-presentation}
 X=\bigcup_{j=1}^{M}\pi_j(C_j)
\end{equation}
a \emph{starred presentation} of \(X\). Its \emph{starred format} and \emph{starred degree} are
\(\mathcal F_*=\max_j n_j\) and \(D_*=\sum_{j=1}^M D(\mathcal P_j)\), respectively. For the empty union representing
the empty set in \(I^n\), we set \(\mathcal F_*=n\) and \(D_*=0\). We use \(\mathfrak f=(F,\ell,\delta)\) for upper bounds
on the ambient dimension, chain length, and differential degree of the chain, respectively. We write
\(\poly_{\mathfrak f}(D_1,\ldots,D_m)\) for a bound of the form
\(C_{\mathfrak f}(1+D_1+\cdots+D_m)^{c_{\mathfrak f}}\), where \(C_{\mathfrak f}>0\) and \(c_{\mathfrak f}\in\N\) depend
only on \(\mathfrak f\).

Let \(\R_{\mathrm{rPf}}\) denote the expansion of the ordered real field by the restrictions to \(I^n\) of all Pfaffian
functions defined on an open neighborhood of \(I^n\), extended by zero outside the cube. Throughout, \emph{definable
sets} and \emph{definable maps} are first-order definable in this structure with real parameters. Every restricted
Pfaffian function is restricted real analytic, so \(\R_{\mathrm{rPf}}\) is a reduct of the \(o\)-minimal structure
\(\R_{\mathrm{an}}\) and is therefore \(o\)-minimal~\cite[Chapters~1, 3, and~4]{vdD}. In particular, every definable
set has finitely many connected components, each of which is definable. For a definable set \(A\subseteq\R^m\) and a
definable map \(h:A\to\R^p\), we have \(\dim h(A)\le\dim A\). The Euclidean closure \(\overline A\) is also definable,
with \(\dim\overline A=\dim A\).

Suppose that \(X\subseteq I^n\) has a semi-Pfaffian presentation \(\mathcal P\) with complexity parameters
\(\mathfrak f=(n,\ell,\delta)\) and \(D(\mathcal P)\le D\). Let \(C_1,\ldots,C_c\) be the connected components of \(X\).
For any subset \(J\subseteq\{1,\ldots,c\}\) and any coordinate projection \(\pi:I^n\to I^m\), write
\(Y_{J,\pi}=\pi(\bigsqcup_{j\in J}C_j)\).

\begin{lemma}\label{lem:component-projections}
We have \(c\le\poly_{\mathfrak f}(D)\), and each \(Y_{J,\pi}\) admits a starred presentation of starred format at most
\(n\) and starred degree at most \(\poly_{\mathfrak f}(D)\).
\end{lemma}
\begin{proof}
The number \(c\) is the zeroth Betti number of \(X\), so the Betti number bound for semi-Pfaffian
sets~\cite[Remark~10 and Fact~17]{BV} gives \(c\le\poly_{\mathfrak f}(D)\). If \(J\ne\varnothing\), the expression
\(Y_{J,\pi}=\bigcup_{j\in J}\pi(C_j)\) is a starred presentation of starred format \(n\) and starred degree
\(|J|D(\mathcal P)\le cD\le\poly_{\mathfrak f}(D)\). If \(J=\varnothing\), take the empty union.
\end{proof}

We use the next two quantitative results to construct continuous branches in this section and to cover rational
points of bounded height in Section~\ref{sec:ax}, respectively. A cylindrical cell decomposition \(\mathscr D\) of \(I^m\) is
\emph{compatible} with the sets \(Y_i\subseteq I^m\) if each \(Y_i\) is a union of cells of \(\mathscr D\).

\begin{theorem}[{\cite[Theorem~1]{BV}}]\label{thm:pfaffian-cell-decomposition}
Fix \(\mathfrak f=(F,\ell,\delta)\). There is a format bound \(F_0\) depending only on \(\mathfrak f\) with the following
property. Suppose that the restricted sub-Pfaffian sets \(Y_1,\ldots,Y_N\subseteq I^m\) share a chain of length at
most \(\ell\) and differential degree at most \(\delta\) and have starred format at most \(F\) and starred degree at most
\(D\). For any prescribed ordering of the coordinates, \(I^m\) admits a cylindrical cell decomposition \(\mathscr D\)
compatible with all \(Y_i\) and satisfying \(\#\mathscr D\le\poly_{\mathfrak f}(N,D)\). Each cell has starred format at
most \(F_0\) and starred degree at most \(\poly_{\mathfrak f}(D)\).
\end{theorem}

Following the definition preceding Theorem~2 in~\cite{BNZ}, a \emph{basic block} is a nonempty connected definable \(C^1\) embedded manifold
\(B\subseteq\R^m\) contained in a connected semialgebraic \(C^1\) embedded manifold \(S\supseteq B\) of the same
dimension. By the inverse function theorem, \(B\) is relatively
open in \(S\). A zero-dimensional basic block is a singleton. For a rational number \(a/b\) in lowest terms with \(b>0\),
define its height by \(\Ht(a/b)=\max\{|a|,b\}\). For a rational vector \(\vct{\xi}=(\xi_1,\ldots,\xi_m)\in\Q^m\), set
\(\Ht(\vct{\xi})=\max_{1\le j\le m}\Ht(\xi_j)\). For \(Y\subseteq\R^m\) and \(H\ge2\), denote the set of rational points in \(Y\) of
height at most \(H\) by
\[
 Y(1,H)=\{\vct{\xi}\in Y\cap\Q^m:\Ht(\vct{\xi})\le H\}.
\]
Taking the starred presentation of \(Y\) as an atomic predicate and using the filtration conventions
of~\cite[Definition~7]{BV} and~\cite[Section~3]{BNZ}, we obtain the following covering bound for rational points
directly from the basic block covering theorem of Binyamini--Novikov--Zak~\cite[Theorem~2]{BNZ} with degree \(g=1\).

\begin{corollary}[{\cite[Theorem~2]{BNZ}}]\label{cor:rational-block-cover}
Let \(Y\subseteq I^m\) be a restricted sub-Pfaffian set admitting a starred presentation with complexity parameters
bounded by \(\mathfrak f=(F,\ell,\delta)\) and starred degree at most \(D\). For every \(H\ge2\), the set \(Y(1,H)\) can be
covered by at most \(\poly_{\mathfrak f}(D,\log H)\) basic blocks contained in \(Y\).
\end{corollary}

\subsection{Incidence sets and continuous branches}\label{subsec:incidence}

Fix a proper Zariski closed set \(V\subsetneq\A^1\times\Gm^r\) and a constructible set \(U\subseteq V\). For \(U=U(V)\),
we use the construction below to count points in \(\PsiQ^{-1}(U(V))\). For \(U=\A^1\times Y'\) with \(Y'\subseteq\Gm^r\), the same construction
counts points in \(\PhiQ^{-1}(Y')\).

Since the phases \(q_j\) have degree at most \(d\), there is a constant \(C_0>0\) depending only on \(\vct{q}\) such that,
for every \(R\ge2\),
\begin{equation}\label{eq:height-scale}
 H_R=\lceil C_0(1+R^d)\rceil
 \ge|\RePart q_j(z)|+|\ImPart q_j(z)|+1
 \qquad(|z|\le R,\ 1\le j\le r).
\end{equation}
For fixed \(R\ge2\), take \(\vct{t}=(t_1,\ldots,t_r)^{\mathsf T}\in[-H_R,H_R]^r\) as a real parameter vector and \(z=x+\ii y\in\C\)
as a complex variable. Write \(\vct{w}(\vct{t},z)=e^{2\pi\ii(\vct{q}(z)-\vct{t})}\) and define the incidence set
\(\mathcal E_R\subseteq[-H_R,H_R]^r\times\C\) by
\begin{equation}\label{eq:incidence}
 (\vct{t},z)\in\mathcal E_R
 \quad\Longleftrightarrow\quad
 |z|\le R,\quad \RePart\vct{q}(z)-\vct{t}\in[0,1)^r,\quad
 \bigl(z,\vct{w}(\vct{t},z)\bigr)\in U.
\end{equation}
When \(\vct{t}\in\Z^r\), we have \(\vct{w}(\vct{t},z)=\PhiQ(z)\). Conversely, every point \(z\) satisfying \(|z|\le R\) and
\(\PsiQ(z)\in U\) determines a unique integer vector \(\vct{t}\in[-H_R,H_R]^r\cap\Z^r\) with
\((\vct{t},z)\in\mathcal E_R\), where \(t_j=\lfloor\RePart q_j(z)\rfloor\).

Write \(q_j(x+\ii y)\) as \(A_j(x,y)+\ii B_j(x,y)\), where \(A_j,B_j\in\R[x,y]\). Adjoin auxiliary variables
\(\vct{v},\vct{\tau}\in\R^r\) to \((\vct{t},x,y)\) to obtain the enlarged coordinate system
\((\vct{t},x,y,\vct{v},\vct{\tau})\in\R^{3r+2}\). For each \(\vct{c}=(c_1,\ldots,c_r)\in\{1/4,3/4\}^r\), set
\(J_{1/4}=[-1/4,1/4]\) and \(J_{3/4}=(-1/4,1/4)\), and let \(\mathcal D_{R,\vct{c}}\) consist of the points satisfying
\[
 x^2+y^2\le R^2,\qquad \vct{t},\vct{v}\in[-H_R,H_R]^r,\qquad \tau_j\in J_{c_j}\quad(1\le j\le r)
\]
and the polynomial equations
\begin{equation}\label{eq:auxiliary-coordinates}
 v_j=B_j(x,y),\qquad \tau_j=A_j(x,y)-t_j-c_j,\qquad 1\le j\le r
\end{equation}
in the coordinates \((\vct{t},x,y,\vct{v},\vct{\tau})\). Each \(\mathcal D_{R,\vct{c}}\) lies in the open box
\[
 \mathcal O_R=(-H_R-1,H_R+1)^r\times(-R-1,R+1)^2\times(-H_R-1,H_R+1)^r\times(-3/8,3/8)^r.
\]
On \(\mathcal O_R\) define the real analytic functions
\begin{equation}\label{eq:chain}
 E_j=e^{-2\pi v_j},\qquad T_j=\tan(\pi\tau_j),\qquad L_j=(1+T_j^2)^{-1},\qquad 1\le j\le r,
\end{equation}
whose nonzero partial derivatives are
\begin{equation}\label{eq:chain-derivatives}
 \frac{\partial E_j}{\partial v_j}=-2\pi E_j,\qquad
 \frac{\partial T_j}{\partial\tau_j}=\pi(1+T_j^2),\qquad
 \frac{\partial L_j}{\partial\tau_j}=-2\pi T_j L_j.
\end{equation}
In the order \(E_1,\ldots,E_r,T_1,\ldots,T_r,L_1,\ldots,L_r\), the equations in~\eqref{eq:chain-derivatives} define a
Pfaffian chain on \(\mathcal O_R\) of length \(3r\) and differential degree at most \(2\), independently of \(d\) and the radius \(R\). On \(\mathcal D_{R,\vct{c}}\), equation~\eqref{eq:auxiliary-coordinates} gives
\(q_j(x+\ii y)-t_j=c_j+\tau_j+\ii v_j\). The half-angle formulas therefore give
\begin{equation}\label{eq:torus-coordinate-chain}
 w_j=e^{2\pi\ii c_j}E_j e^{2\pi\ii\tau_j}
    =e^{2\pi\ii c_j}E_j(1-T_j^2+2\ii T_j)L_j.
\end{equation}

Since \(U\subseteq\A^1\times\Gm^r\) is constructible, we can fix a Boolean formula \(\Theta\) and Laurent polynomials
\(F_1,\ldots,F_M\in\C[Z,W_1^{\pm1},\ldots,W_r^{\pm1}]\), indexed by occurrence with repetitions allowed, such that
\((z,\vct{w})\in U\iff\Theta(F_1(z,\vct{w})=0,\ldots,F_M(z,\vct{w})=0)\). For each \(\nu\), multiply by a suitable
monomial \(\vct{W}^{\vct{b}_\nu}\) with \(\vct{b}_\nu\in\Z_{\ge0}^r\) to clear the negative powers and obtain an
ordinary polynomial \(G_\nu(Z,\vct{W})=\vct{W}^{\vct{b}_\nu}F_\nu(Z,\vct{W})\in\C[Z,W_1,\ldots,W_r]\). Since
\(w_j\ne0\) for every coordinate, we have \(F_\nu(z,\vct{w})=0\iff G_\nu(z,\vct{w})=0\). Fix \(\vct{c}\) and substitute
\(Z=x+\ii y\) and the right-hand side of~\eqref{eq:torus-coordinate-chain} into \(G_\nu\). Write \(f_\nu,g_\nu\) for the real and
imaginary parts of the resulting expression. Both are real Pfaffian functions on \(\mathcal O_R\) in the
chain~\eqref{eq:chain}, and on \(\mathcal D_{R,\vct{c}}\) we have
\(G_\nu(x+\ii y,\vct{w})=0\iff(f_\nu=0\land g_\nu=0)\). Thus the corresponding piece of the incidence set
\[
 \mathcal E_{R,\vct{c}}:=\bigl\{(\vct{t},x,y,\vct{v},\vct{\tau})\in\mathcal D_{R,\vct{c}}:(x+\ii y,\vct{w})\in U\bigr\}
\]
is defined precisely by the conditions defining \(\mathcal D_{R,\vct{c}}\) together with the real Pfaffian condition \(\Theta((f_1=0\land g_1=0),\ldots,(f_M=0\land g_M=0))\).

Write \(\delta_\nu=d(G_\nu)\), using the degree convention of Section~\ref{subsec:inputs}. Introduce the coordinatewise affine transformation
\[
 \widetilde t_j=\frac{t_j+H_R}{2H_R},\quad
 \widetilde v_j=\frac{v_j+H_R}{2H_R},\quad
 \widetilde x=\frac{x+R}{2R},\quad
 \widetilde y=\frac{y+R}{2R},\quad
 \widetilde\tau_j=2\tau_j+\frac12,
\]
which takes the closed box \([-H_R,H_R]^r\times[-R,R]^2\times[-H_R,H_R]^r\times[-1/4,1/4]^r\) containing
\(\mathcal E_{R,\vct{c}}\) onto \(I^{3r+2}\). Denote the image of \(\mathcal E_{R,\vct{c}}\) by
\(\widetilde{\mathcal E}_{R,\vct{c}}\) and its restricted semi-Pfaffian presentation constructed above by
\(\mathcal P_{R,\vct{c}}\). Each \(w_j\) is a polynomial of degree at most \(4\) in the chain coordinates, so each pair
\(f_\nu,g_\nu\) contributes at most \(8\delta_\nu\) to the ordinary degree. Including the equations
in~\eqref{eq:auxiliary-coordinates}, the disk condition, and the coordinate bounds, and observing that a
coordinatewise affine substitution preserves degree bounds, we obtain
\[
 D(\mathcal P_{R,\vct{c}})\le 8\sum_{\nu=1}^{M}\delta_\nu+2rd+6r+2=:D_0,
\]
where \(D_0\) depends only on \(\vct{q}\) and the fixed defining formula for \(U\), independently of \(R\) and \(\vct{c}\).
Together with Lemma~\ref{lem:component-projections}, this gives the following uniform complexity bound.

\begin{proposition}\label{prop:incidence-complexity}
For every \(R\ge2\) and \(\vct{c}\in\{1/4,3/4\}^r\), the presentation \(\mathcal P_{R,\vct{c}}\) of \(\widetilde{\mathcal E}_{R,\vct{c}}\) satisfies
\[
 n=3r+2,\qquad \ell=3r,\qquad \delta\le2,\qquad D(\mathcal P_{R,\vct{c}})\le D_0.
\]
Every coordinate projection of any union of its connected components admits a starred presentation of starred
format at most \(3r+2\) and starred degree at most \(\poly_r(D_0)\).
\end{proposition}

\begin{lemma}\label{lem:branches}
Assume~\eqref{eq:independence}. There is a format bound \(\mathfrak f_1(r)\) depending only on \(r\) such that, for
every \(R\ge2\), there are a nonnegative integer \(M_R\), definable cells \(Y_{\ell,R}\subseteq[-H_R,H_R]^r\), and
continuous definable functions \(h_{\ell,R}\colon Y_{\ell,R}\to\C\) for \(1\le\ell\le M_R\) satisfying
\begin{equation}\label{eq:branches}
 \mathcal E_R=\bigsqcup_{\ell=1}^{M_R}
 \bigl\{(\vct{t},h_{\ell,R}(\vct{t})):\vct{t}\in Y_{\ell,R}\bigr\},
 \qquad M_R\le\poly_r(D_0).
\end{equation}
After coordinatewise affine normalization, the graphs and domains of the branches have starred format at most
\(\mathfrak f_1(r)\) and starred degree at most \(\poly_r(D_0)\).
\end{lemma}
\begin{proof}
Fix \(\vct{t}\in[-H_R,H_R]^r\). By Section~\ref{subsec:phase-group}, the image of the holomorphic map
\(z\mapsto(z,\vct{w}(\vct{t},z))\) is Zariski dense in \(\A^1\times\Gm^r\). Since \(V\) is a proper closed set, its
preimage is a proper analytic subset of \(\C\) and hence meets the closed disk \(|z|\le R\) in finitely many points. As
\(U\subseteq V\), equation~\eqref{eq:incidence} gives
\begin{equation}\label{eq:finite-incidence-fiber}
 \#\{z\in\C:(\vct{t},z)\in\mathcal E_R\}<\infty
 \qquad(\vct{t}\in[-H_R,H_R]^r).
\end{equation}

In normalized coordinates, project all \(2^r\) pieces \(\widetilde{\mathcal E}_{R,\vct{c}}\) onto the parameter coordinates
and the two real coordinates of \(z\). The union of the projections is precisely the normalized image of
\(\mathcal E_R\). By Proposition~\ref{prop:incidence-complexity}, the projections have starred format at most \(3r+2\)
and starred degree at most \(\poly_r(D_0)\). They share the Pfaffian chain obtained from~\eqref{eq:chain} by affine
substitution. Order the parameter coordinates first and apply Theorem~\ref{thm:pfaffian-cell-decomposition} to these \(2^r\) projections to obtain
a compatible cylindrical cell decomposition. Consider a cell contained in their union. If either of its last two
stages were an interval, then any fixed point of its base cell would correspond to infinitely many values of \(z\),
contrary to~\eqref{eq:finite-incidence-fiber}. Thus both stages are graphs of functions. Returning to the original
coordinates gives a continuous definable function \(z=h_{\ell,R}(\vct{t})\) on the corresponding cell in parameter space. Taking the union over
these cells gives~\eqref{eq:branches}. Theorem~\ref{thm:pfaffian-cell-decomposition} also gives \(M_R\le\poly_r(D_0)\) and bounds the starred
format and starred degree of each normalized graph by \(\mathfrak f_1(r)\) and \(\poly_r(D_0)\), respectively. Each
normalized domain is the projection of its graph onto the parameter coordinates. Composing this projection with the
starred presentation of the graph gives the same bounds for the domain.
\end{proof}

\subsection{Local analyticity and constancy}

Lemma~\ref{lem:branches} gives continuous definable branches \(h_{\ell,R}\). To apply Ax's theorem on a basic block
and extend local constancy to the whole block, we need the following two lemmas on local real analyticity and
propagation of constancy.

\begin{lemma}\label{lem:analytic-graph}
Suppose that the graph of \(h:Y\to\R^m\) is a restricted sub-Pfaffian set and that \(S\subseteq Y\) is a Nash manifold.
Then every nonempty relatively open set \(O\subseteq S\) contains a nonempty relatively open subset \(P\subseteq O\)
such that \(h|_P\) is real analytic.
\end{lemma}
\begin{proof}
If \(k=\dim S=0\), the conclusion is immediate. Suppose that \(k\ge1\). Take a Nash chart at a point of \(O\) and
restrict its coordinate image to a bounded open ball centered at the coordinates of the point and with preimage
contained in \(O\). Denote the resulting chart by \(\varphi:V\to\Omega\), where \(V\subseteq O\) and
\(\Omega\subseteq\R^k\). Since the graph of \(h\) is definable in \(\R_{\mathrm{an}}\) and \(\varphi^{-1}\) is
semialgebraic, the components of \(h\circ\varphi^{-1}\) are definable in \(\R_{\mathrm{an}}\). By analytic cell
decomposition for globally subanalytic sets~\cite[Theorem~4.2 and the paragraph following it]{vdDM}, we can partition \(\Omega\) into finitely many
analytic cells on each of which the components of \(h\circ\varphi^{-1}\) are real analytic. Since \(\dim\Omega=k\),
there is at least one \(k\)-dimensional cell \(C\subseteq\Omega\). This cell \(C\) is open in \(\Omega\), so
\(P=\varphi^{-1}(C)\subseteq O\) has the required property.
\end{proof}

\begin{lemma}\label{lem:propagation-of-constancy}
Let \(B\) be a connected definable manifold and let \(h_0:B\to\R^{d_0}\) be a continuous definable map. If every
nonempty relatively open subset of \(B\) contains a nonempty relatively open subset on which \(h_0\) is constant, then
\(h_0\) is constant on \(B\).
\end{lemma}
\begin{proof}
Let
\[
 L=\bigl\{\vct{\xi}\in B:\exists\,\varepsilon>0,\
    h_0(\vct{\eta})=h_0(\vct{\xi})\text{ for all }\vct{\eta}\in B\text{ with }\|\vct{\eta}-\vct{\xi}\|<\varepsilon\bigr\}.
\]
The set \(L\) is definable and relatively open in \(B\). By hypothesis, \(L\) is dense in \(B\). By the \(o\)-minimality of
\(\R_{\mathrm{rPf}}\), the set \(L\) has only finitely many connected components. Since \(h_0\) is constant on each
component, \(h_0(L)\) is finite. For any \(\vct{\xi}\in B\), take a sequence of points of \(L\) converging to
\(\vct{\xi}\). Continuity gives \(h_0(\vct{\xi})\in\overline{h_0(L)}=h_0(L)\). Thus the connected set \(h_0(B)\) lies in
the finite set \(h_0(L)\) and must be a singleton.
\end{proof}

\section{Ax's theorem and polylogarithmic bounds}\label{sec:ax}

By Corollary~\ref{cor:rational-block-cover} and Lemma~\ref{lem:branches}, a polylogarithmic number of basic blocks covers the integer vectors in the domains of the branches \(h_{\ell,R}\). In this section we combine this covering with Ax's theorem to prove Theorem~\ref{thm:structure} and the weighted counting estimates.

\subsection{Zariski closures of analytic arcs}\label{subsec:mixed-transcendence}

Let \(\Delta\subseteq\C\) be a disk centered at \(0\), and let \(\mathcal O(\Delta)\) be the ring of holomorphic functions on \(\Delta\). All transcendence degrees below are computed in the field of meromorphic functions on \(\Delta\). We will use the following one-variable analytic form of the Ax--Schanuel theorem, which follows directly from~\cite[Corollaries~1 and~2 to Theorem~3]{Ax}.

\begin{theorem}[Ax--Schanuel]\label{thm:ax}
Let \(\upsilon_1,\ldots,\upsilon_m\in\mathcal O(\Delta)\), and let
\(\rho=\dim_\Q\operatorname{span}_\Q\{\upsilon_1-\upsilon_1(0),\ldots,\upsilon_m-\upsilon_m(0)\}\).
If \(\rho>0\), then
\begin{equation}\label{eq:ax}
 \td_\C\C(\upsilon_1,\ldots,\upsilon_m,e^{\upsilon_1},\ldots,e^{\upsilon_m})\ge\rho+1.
\end{equation}
\end{theorem}

For a holomorphic map \(\vct{a}=(a_1,\ldots,a_N)\) on \(\Delta\), the kernel of the evaluation homomorphism from the
coordinate ring to the meromorphic function field is a prime ideal. Hence \(\overline{\vct{a}(\Delta)}^{\Zar}\) is
irreducible and has dimension \(\td_\C\C(a_1,\ldots,a_N)\). When some coordinates take values in \(\Gm\), the same
conclusion follows using the Laurent coordinate ring.

In the next two lemmas, assume that \(r\ge2\) and that \(\vct{q}\in\C[z]^r\) satisfies~\eqref{eq:independence}. Let
\(z,t_1,\ldots,t_r\in\mathcal O(\Delta)\), write \(\vct{t}=(t_1,\ldots,t_r)^{\mathsf T}\),
\(\vct{\upsilon}=2\pi\ii(\vct{q}(z)-\vct{t})\), and \(\vct{w}=e^{\vct{\upsilon}}\), and assume that
\begin{equation}\label{eq:label-transcendence-degree}
 \td_\C\C(t_1,\ldots,t_r)\le1.
\end{equation}
Let \(\rho\) denote the \(\Q\)-linear rank of \(\upsilon_1,\ldots,\upsilon_r\) modulo constants.

\begin{lemma}\label{lem:mixed-ax}
Let \(V\subseteq\A^1\times\Gm^r\) be Zariski closed with \(\dim V\le r-1\), and suppose that
\((z,\vct{w})(\Delta)\subseteq V\). If \(z\) is nonconstant, there is an algebraic torus coset \(T\subseteq\Gm^r\) such
that
\begin{equation}\label{eq:mixed-ax}
 \overline{(z,\vct{w})(\Delta)}^{\Zar}=\A^1\times T\subseteq V.
\end{equation}
\end{lemma}
\begin{proof}
Let \(L=\{\vct{a}\in\Z^r:\vct{a}\cdot\vct{\upsilon}\in\C\}\). Then \(L\) is a saturated lattice
of rank \(r-\rho\), so \(H_L=\{\vct{\xi}\in\Gm^r:\vct{\xi}^{\vct{a}}=1\text{ for all }\vct{a}\in L\}\) is a subtorus of dimension
\(\rho\). Since \(\vct{w}^{\vct{a}}\) is constant for every \(\vct{a}\in L\), we have
\(\vct{w}(\Delta)\subseteq T:=\vct{w}(0)H_L\). If \(\rho=0\), then \(T=\{\vct{w}(0)\}\). Since \(z\) is nonconstant,
\(z(\Delta)\) is Zariski dense in \(\A^1\), and~\eqref{eq:mixed-ax} follows immediately.

Now suppose that \(\rho>0\) and write \(k_0=\td_\C\C(z,\vct{w})\le\dim V\le r-1\). By Theorem~\ref{thm:ax}, the inclusion \(\C(\vct{\upsilon},\vct{w})\subseteq\C(\vct{t},z,\vct{w})\), and~\eqref{eq:label-transcendence-degree}, we have
\[
 \rho+1\le\td_\C\C(\vct{\upsilon},\vct{w})\le\td_\C\C(\vct{t},z,\vct{w})\le1+k_0.
\]
Thus \(\rho\le r-1\), so we may choose a nonzero vector \(\vct{a}\in L\). Then
\(\vct{a}\cdot\vct{q}(z)=\vct{a}\cdot\vct{t}+c\) for some \(c\in\C\). By~\eqref{eq:independence}, the polynomial
\(\vct{a}\cdot\vct{q}\) is nonconstant, so \(z\) is algebraic over \(\C(\vct{t})\). Combining~\eqref{eq:label-transcendence-degree} with the
nonconstancy of \(z\) gives \(\td_\C\C(\vct{t},z)=\td_\C\C(z)=1\). Hence each \(t_j\) is algebraic over \(\C(z)\), and
therefore
\begin{equation}\label{eq:mixed-lower-bound}
 \rho+1\le\td_\C\C(\vct{\upsilon},\vct{w})
 \le\td_\C\C(\vct{t},z,\vct{w})=\td_\C\C(z,\vct{w})=k_0.
\end{equation}
On the other hand, \(\overline{(z,\vct{w})(\Delta)}^{\Zar}\subseteq\A^1\times T\), and the right-hand side is an
irreducible closed set of dimension \(\rho+1\). By~\eqref{eq:mixed-lower-bound}, the dimension of the left-hand side satisfies
\(k_0\ge\rho+1\), so the two sets coincide. Since \(V\) is closed, \(\A^1\times T\subseteq V\).
\end{proof}

In particular, if \((z(s_0),\vct{w}(s_0))\in U(V)\) for some \(s_0\in\Delta\), then~\eqref{eq:mixed-ax} would give
\(\vct{w}(s_0)\in T\subseteq W(V)\), contrary to the definition of \(U(V)\). Thus \(z\) must be constant. When only the torus coordinates \(\vct{w}\) are constrained,
we must also consider arcs with constant \(z\).

\begin{lemma}\label{lem:torus-ax}
Let \(Y\subseteq\Gm^r\) be Zariski closed with \(\dim Y\le r-2\). If \(\vct{w}(\Delta)\subseteq Y\), then \(\overline{\vct{w}(\Delta)}^{\Zar}\) is an algebraic torus coset contained in \(Y\).
\end{lemma}
\begin{proof}
Write \(Z=\overline{\vct{w}(\Delta)}^{\Zar}\subseteq Y\). If \(z\) is nonconstant, apply Lemma~\ref{lem:mixed-ax} to
\(V=\A^1\times Y\), for which \(\dim V\le r-1\). It gives a coset \(T\) such that
\(\overline{(z,\vct{w})(\Delta)}^{\Zar}=\A^1\times T\). The inclusions \(\vct{w}(\Delta)\subseteq T\) and
\((z,\vct{w})(\Delta)\subseteq\A^1\times Z\) imply that \(Z=T\).

If \(z\) is constant, take \(L,H_L,T=\vct{w}(0)H_L\) as in the proof of Lemma~\ref{lem:mixed-ax}. Then \(Z\subseteq T\)
and \(\dim T=\rho\). If \(\rho=0\), the coset \(T\) is a singleton and the result is immediate. If \(\rho>0\), then
\(\C(\vct{\upsilon},\vct{w})\subseteq\C(\vct{t},\vct{w})\). By Theorem~\ref{thm:ax} and~\eqref{eq:label-transcendence-degree},
\[
 \rho+1\le\td_\C\C(\vct{\upsilon},\vct{w})\le\td_\C\C(\vct{t},\vct{w})\le1+\dim Z.
\]
It follows that \(\dim Z=\dim T\), and the irreducibility of \(T\) gives \(Z=T\).
\end{proof}

\subsection{Constancy and preimage counts}\label{subsec:whole-blocks}

Fix a branch \(h=h_{\ell,R}:Y_{\ell,R}\to\C\) from Lemma~\ref{lem:branches} and a basic block
\(B\subseteq Y_{\ell,R}\). Write \(\vct{w}(\vct{t})=e^{2\pi\ii(\vct{q}(h(\vct{t}))-\vct{t})}\). The next proposition gives constancy criteria for
\(h\) and \(\vct{w}\) on \(B\).

\begin{proposition}\label{prop:block}
\begin{enumerate}
 \item Let \(V\subseteq\A^1\times\Gm^r\) be Zariski closed with \(\dim V\le r-1\). If \((h,\vct{w})(B)\subseteq U(V)\), then \(h|_B\) is constant.
 \item Let \(Y\subseteq\Gm^r\) be Zariski closed with \(\dim Y\le r-2\). If \(\vct{w}(B)\subseteq Y^{\cf}\), then \(\vct{w}|_B\) is constant.
\end{enumerate}
\end{proposition}
\begin{proof}
If \(\dim B=0\), the connected manifold \(B\) is a singleton and both assertions are immediate. In (i), if \(r=1\) then
\(\dim V\le0\), so \((h,\vct{w})(B)\) is a connected subset of the finite set \(V\) and is again a singleton. In (ii),
\(\varnothing\ne\vct{w}(B)\subseteq Y\) and \(\dim Y\le r-2\) already imply \(r\ge2\). We may thus assume that
\(k=\dim B>0\) and \(r\ge2\).

We first construct a local analytic neighborhood and a complexification in one variable for both cases, starting
from an arbitrary nonempty relatively open subset \(O\) of \(B\). Choose a connected semialgebraic \(C^1\) embedded manifold \(S\supseteq B\) of
dimension \(k\). By the inverse function theorem, both \(B\) and \(O\) are relatively open in \(S\). By the finite Nash
stratification theorem in Section~\ref{subsec:inputs}, we can partition \(S\) into finitely many connected Nash
submanifolds, say \(S=\bigsqcup_{\nu=1}^N S_\nu\). Write \(S_{<k}=\bigsqcup_{\dim S_\nu<k}S_\nu\). Since \(S_{<k}\) has
empty interior in \(S\), we can choose \(\vct{t}_0\in O\setminus S_{<k}\). Let \(S_\mu\) be the stratum containing
\(\vct{t}_0\). Then \(\dim S_\mu=k\), so \(S_\mu\) is relatively open in \(S\). Take a Nash chart
\(\varphi:D\to\Omega\subseteq\R^k\) on \(S_\mu\) at \(\vct{t}_0\) as in Section~\ref{subsec:inputs}. Choose an open ball
\(\Omega_0\) centered at \(\varphi(\vct{t}_0)\) and contained in \(\varphi(D\cap O)\), and set
\(M_0=\varphi^{-1}(\Omega_0)\subseteq O\). Then \(M_0\) is a Nash manifold relatively open in \(B\). By
Lemma~\ref{lem:branches}, the normalized graph of \(h\) is restricted sub-Pfaffian. Applying
Lemma~\ref{lem:analytic-graph} to \(h\) and \(M_0\) in normalized coordinates and returning to the original coordinates,
we obtain a nonempty relatively open subset \(M_1\) of \(M_0\) such that \(h|_{M_1}\) is real analytic. Choose a convex
open box \(Q=I_1\times\cdots\times I_k\subseteq\varphi(M_1)\) and set \(P=\varphi^{-1}(Q)\subseteq M_1\subseteq O\).
Then \(P\) is a nonempty relatively open subset of \(B\).

For arbitrary \(\vct{a},\vct{b}\in Q\), let \(\vct{\sigma}(s)=(1-s)\vct{a}+s\vct{b}\) and \(J=\{s\in\R:\vct{\sigma}(s)\in Q\}\supseteq[0,1]\). For \(s\in J\), set
\[
 \vct{t}(s)=\varphi^{-1}(\vct{\sigma}(s)),\qquad z(s)=h(\vct{t}(s)),\qquad
 \vct{\omega}(s)=e^{2\pi\ii(\vct{q}(z(s))-\vct{t}(s))},
\]
so that \(\vct{\omega}(s)=\vct{w}(\vct{t}(s))\) on \(J\). The components of \(\vct{t}\) are Nash functions of one
variable and \(z\) is real analytic on \(J\). Hence there is a complex disk \(\Delta\) centered at \(0\), with
\(\Delta\cap\R\subseteq J\), such that \(t_1,\ldots,t_r,z\) extend holomorphically to \(\Delta\). On \(\Delta\), define
\(\vct{\omega}\) by the same formula. By Lemma~\ref{rem:nash-complexification}, each \(t_j\) is algebraic over \(\C(s)\),
so \(\td_\C\C(t_1,\ldots,t_r)\le1\).

\textup{(i)} We have \((z(s),\vct{\omega}(s))\in U(V)\subseteq V\) for all \(s\in\Delta\cap\R\), so the identity
theorem gives \((z,\vct{\omega})(\Delta)\subseteq V\). If \(z\) were nonconstant on \(\Delta\), Lemma~\ref{lem:mixed-ax}
would give a coset \(T\) such that \(\overline{(z,\vct{\omega})(\Delta)}^{\Zar}=\A^1\times T\subseteq V\).
Equation~\eqref{eq:coefficient-target-definition} would then imply \(\vct{\omega}(0)\in T\subseteq W(V)\), contrary to
\((z(0),\vct{\omega}(0))\in U(V)\). Thus \(z\) is constant on \(\Delta\) and on all of \(J\). In particular, \(z(0)=z(1)\).
Since \(\vct{a},\vct{b}\in Q\) were arbitrary, \(h|_P\) is constant. Now \(B\) is connected and \(h|_B\) is continuous and
definable, so Lemma~\ref{lem:propagation-of-constancy} shows that \(h|_B\) is constant.

\textup{(ii)} For all \(s\in\Delta\cap\R\) we have \(\vct{\omega}(s)\in Y^{\cf}\subseteq Y\), so the identity theorem
gives \(\vct{\omega}(\Delta)\subseteq Y\). By Lemma~\ref{lem:torus-ax}, \(T=\overline{\vct{\omega}(\Delta)}^{\Zar}\) is
a torus coset contained in \(Y\). If \(\dim T>0\), then~\eqref{eq:coset-locus} would give
\(\vct{\omega}(0)\in T\subseteq Y^{\pos}\), contrary to \(\vct{\omega}(0)\in Y^{\cf}\). Hence \(T\) is a singleton and
\(\vct{\omega}\) is constant on \(\Delta\) and on all of \(J\), so \(\vct{w}|_P\) is constant. The exponential expression
for \(\vct{w}|_B\) shows that it is continuous. On each of the finitely many pieces in
Section~\ref{subsec:incidence}, equations~\eqref{eq:auxiliary-coordinates} and~\eqref{eq:torus-coordinate-chain} show that its real
and imaginary parts are definable. Lemma~\ref{lem:propagation-of-constancy} now implies that \(\vct{w}|_B\) is constant.
\end{proof}

Every invertible affine map \(L:\R^r\to\R^r\) is a semialgebraic \(C^1\) diffeomorphism. Thus if
\(E\subseteq Y\subseteq\R^r\) and basic blocks \(B_j\subseteq L(Y)\) cover \(L(E)\), their preimages
\(L^{-1}(B_j)\subseteq Y\) are basic blocks covering \(E\). The restrictions of continuous definable maps are preserved
under this change of coordinates.

In what follows, assume that \(r\ge2\) and that \(\vct{q}\) satisfies~\eqref{eq:independence}. Let
\(V\subseteq\A^1\times\Gm^r\) and \(Y\subseteq\Gm^r\) be Zariski closed sets with \(\dim V\le r-1\) and \(\dim Y\le r-2\),
respectively, and let \(Y'\subseteq Y^{\cf}\) be constructible.

\begin{proposition}\label{prop:counts}
There is a nonnegative integer \(b_r\) depending only on \(r\) such that the following hold.
\begin{enumerate}
 \item There is a constant \(C_{\vct{q},V}>0\), independent of \(R\), such that for every \(R\ge2\),
 \begin{equation}\label{eq:off-target-count}
  \#\{z:|z|\le R,\ \PsiQ(z)\in U(V)\}\le C_{\vct{q},V}\log^{b_r} R.
 \end{equation}
 \item If \(\#\PhiQ^{-1}(\vct{\beta})\le K\) for every \(\vct{\beta}\in Y'\), then there is a constant \(C_{\vct{q},Y,Y',K}>0\), independent of \(R\), such that for every \(R\ge2\),
 \begin{equation}\label{eq:coset-complement-count}
  \#\{z:|z|\le R,\ \PhiQ(z)\in Y'\}\le C_{\vct{q},Y,Y',K}\log^{b_r} R.
 \end{equation}
\end{enumerate}
\end{proposition}
\begin{proof}
For any proper closed set \(V_0\subsetneq\A^1\times\Gm^r\), any constructible subset \(U\subseteq V_0\), and any
\(R\ge2\), let \(Z_R(U)=\{z\in\C:|z|\le R,\ \PsiQ(z)\in U\}\). By the half-open interval condition
\(0\le\RePart q_j(z)-t_j<1\), each \(z\in Z_R(U)\) determines a unique integer vector \(\vct{t}\in\Z^r\) with
\(t_j=\lfloor\RePart q_j(z)\rfloor\). Hence the coordinate projection gives a bijection
\((\vct{t},z)\mapsto z:\mathcal E_R\cap(\Z^r\times\C)\xrightarrow{\sim} Z_R(U)\). The branch
decomposition~\eqref{eq:branches} of Lemma~\ref{lem:branches} therefore yields
\[
 Z_R(U)=\bigcup_{\ell=1}^{M_R}h_{\ell,R}(Y_{\ell,R}\cap\Z^r),\qquad M_R\le\poly_r(D_0).
\]
Let \(\vct{1}=(1,\ldots,1)^{\mathsf T}\) and define the invertible affine normalization map
\begin{equation}\label{eq:label-normalization}
 L_R(\vct{t})=\frac{\vct{t}+H_R\vct{1}}{2H_R}.
\end{equation}
For each \(1\le\ell\le M_R\), write \(X_{\ell,R}=L_R(Y_{\ell,R})\subseteq[0,1]^r\). If \(\vct{t}\in Y_{\ell,R}\cap\Z^r\),
then \(0\le t_j+H_R\le2H_R\), so \(L_R(\vct{t})\) is a rational point of height at most \(2H_R\). By Lemma~\ref{lem:branches} and
Proposition~\ref{prop:incidence-complexity}, the sets \(X_{\ell,R}\) have starred format at most \(\mathfrak f_1(r)\)
and a common starred degree bound \(D_1\le\poly_r(D_0)\). The length and differential degree of their common Pfaffian
chain are bounded in terms of \(r\) alone. Apply Corollary~\ref{cor:rational-block-cover} to \(X_{\ell,R}\) with \(H=2H_R\) and take the
images of the resulting blocks under \(L_R^{-1}\). This gives basic blocks
\(C_{\ell,1},\ldots,C_{\ell,N_{\ell,R}}\subseteq Y_{\ell,R}\) covering \(Y_{\ell,R}\cap\Z^r\), with
\[
 N_{\ell,R}\le c_r\bigl(1+D_1+\log(2H_R)\bigr)^{b_r},
\]
where \(c_r>0\) and \(b_r\in\N\) depend only on \(r\). Once \(\vct{q}\) and the defining formula for \(U\) are fixed, \(D_0\)
is independent of \(R\). Since~\eqref{eq:height-scale} gives \(\log(2H_R)=O_{\vct{q}}(\log R)\) and we have
\(M_R,D_1\le\poly_r(D_0)\), it follows that
\[
 Z_R(U)=\bigcup_{\ell=1}^{M_R}\bigcup_{j=1}^{N_{\ell,R}}h_{\ell,R}(C_{\ell,j}\cap\Z^r),\qquad
 \sum_{\ell=1}^{M_R}N_{\ell,R}\le C_{\vct{q},U}\log^{b_r} R.
\]
For each \((\ell,j)\), write \(\vct{w}_\ell(\vct{t})=\vct{w}(\vct{t},h_{\ell,R}(\vct{t}))\).

\textup{(i)} Take \(V_0=V\) and \(U=U(V)\). By~\eqref{eq:incidence}, we have
\((h_{\ell,R},\vct{w}_\ell)(C_{\ell,j})\subseteq U(V)\), so Proposition~\ref{prop:block}(i) shows that
\(h_{\ell,R}|_{C_{\ell,j}}\) is constant. Each block contributes at most \(1\) point, and therefore
\(\#Z_R(U(V))\le\sum_{\ell=1}^{M_R}N_{\ell,R}\le C_{\vct{q},V}\log^{b_r} R\).

\textup{(ii)} Take \(V_0=\A^1\times Y\) and \(U=\A^1\times Y'\), so \(Z_R(U)=\{z:|z|\le R,\ \PhiQ(z)\in Y'\}\).
By~\eqref{eq:incidence}, we have \(\vct{w}_\ell(C_{\ell,j})\subseteq Y'\subseteq Y^{\cf}\). Hence
Proposition~\ref{prop:block}(ii) gives a point \(\vct{\beta}_{\ell,j}\in Y'\) such that
\(\vct{w}_\ell(C_{\ell,j})=\{\vct{\beta}_{\ell,j}\}\). For each \(\vct{t}\in C_{\ell,j}\cap\Z^r\), we therefore have
\(\PhiQ(h_{\ell,R}(\vct{t}))=\vct{\beta}_{\ell,j}\), that is,
\(h_{\ell,R}(C_{\ell,j}\cap\Z^r)\subseteq\PhiQ^{-1}(\vct{\beta}_{\ell,j})\). Each block contributes at most \(K\)
points, so \(\#Z_R(U)\le K\sum_{\ell=1}^{M_R}N_{\ell,R}\le K C_{\vct{q},Y,Y'}\log^{b_r} R\).
\end{proof}

\subsection{Proof of Theorem~\ref{thm:structure}}\label{subsec:polylog-proof}

We first establish a criterion for the uniqueness of a finite union of polynomial preimages of the integers.

\begin{lemma}\label{lem:finite-cover}
Let \(P,Q_1,\ldots,Q_m\in\C[z]\) be nonconstant polynomials and set \(U=\bigcup_{i=1}^{m}Q_i^{-1}(\Z)\), with
\(U=\varnothing\) if \(m=0\). Then either \(P^{-1}(\Z)\subseteq U\) or there is a constant \(c>0\) such that, for all
sufficiently large \(R\),
\[
 \#\{z\in P^{-1}(\Z)\setminus U:|z|\le R\}\ge cR^{\deg P}.
\]
\end{lemma}
\begin{proof}
Suppose first that \(m=0\). Since \(|P(z)|\gg|z|^{\deg P}\) for sufficiently large \(|z|\), we may choose \(c_0>0\) small
enough that, for all sufficiently large \(R\) and all integers \(n\) with \(1\le n\le c_0R^{\deg P}\), the nonempty fiber
satisfies \(P^{-1}(n)\subseteq\{|z|\le R\}\). Since fibers over distinct integers are disjoint, this gives the conclusion.
Now assume \(m\ge1\).

Fix \(Q=Q_i\) and consider the irreducible affine curve \(C=(P,Q)(\C)\subseteq\A^2_\C\) parametrized by the polynomial
map \(z\mapsto(P(z),Q(z))\). Since \(P,Q\) are nonconstant, this map is finite and \(C\) is neither a vertical nor a
horizontal line. We estimate the number of positive integers \(n\le X\) for which
\(P^{-1}(n)\cap Q^{-1}(\Z)\ne\varnothing\), i.e., for which \((n,n')\in C\cap\Z^2\) for some \(n'\in\Z\).
If \(C\) is not defined over \(\Q\), Lemma~\ref{lem:nonrational-curve} shows that \(C\cap\Z^2\) is finite, so there are only \(O(1)\) such integers \(n\).
If \(C\) is defined over \(\Q\), its polynomial parametrization shows, as in the proof of Lemma~\ref{lem:rational-normalization}, that the smooth projective completion of its normalization has genus zero and a unique geometric point at infinity. This point is \(\Q\)-rational, so the normalization of \(C\) is isomorphic to \(\A^1_\Q\).
Choose an affine coordinate \(u\). There are nonconstant polynomials \(A,B\in\Q[u]\) and a nonconstant polynomial \(h\in\C[z]\) such that \(P(z)=A(h(z))\) and \(Q(z)=B(h(z))\).
Outside the finite set \(\Sing(C)\) of singular points (which contributes at most \(O(1)\) integers \(n\)), every integral point \((n,n')\in C\cap\Z^2\) has a unique lift \(u\in\Q\).
Choose a positive integer \(D\) with \(DA\in\Z[u]\), and let \(L\in\Z\setminus\{0\}\) be the leading coefficient of \(DA\).
By \(DA(u)=Dn\) and the rational root theorem, the denominator of \(u\) in lowest terms divides \(L\), so \(u\in L^{-1}\Z\).
If \(k=\deg A\ge2\), then \(1\le A(u)\le X\) implies \(|u|\ll 1+X^{1/k}\). There are at most \(O(1+X^{1/k})=O(1+\sqrt X)\) such values \(u\in L^{-1}\Z\), contributing at most \(O(1+\sqrt X)\) integers \(n\le X\).
If \(\deg A=1\), then \(A^{-1}\in\Q[T]\), and setting \(H=B\circ A^{-1}\in\Q[T]\) gives \(Q=H(P)\in\Q[P]\).
In particular, whenever \(Q_i\notin\Q[P]\), at most \(O(1+\sqrt X)\) positive integers \(n\le X\) satisfy \(P^{-1}(n)\cap Q_i^{-1}(\Z)\ne\varnothing\).

Now write each term satisfying \(Q_i\in\Q[P]\) as \(Q_i=H_i(P)\) with \(H_i\in\Q[T]\), and choose a positive common
denominator \(M\) such that \(MH_i\in\Z[T]\) for every such term (taking \(M=1\) if no such term occurs).
When \(P(z)=n\in\Z\), the condition \(Q_i(z)\in\Z\) is equivalent to \(MH_i(n)\equiv0\pmod M\).
Thus the integers \(n\) covered by these terms form a union of complete residue classes modulo \(M\) (empty if no term satisfies \(Q_i\in\Q[P]\)).
If they cover all residue classes modulo \(M\), then \(P^{-1}(\Z)\subseteq U\).
Otherwise, choose an uncovered residue class. This class contains \(\gg X\) integers \(n\) in \([1,X]\).
By the preceding paragraph, all terms with \(Q_i\notin\Q[P]\) together account for at most \(O(1+\sqrt X)\) of these integers \(n\).
For each of the remaining \(\gg X\) integers \(n\), we have \(P^{-1}(n)\cap Q_i^{-1}(\Z)=\varnothing\) for all \(i\), so the entire nonempty fiber \(P^{-1}(n)\) lies in \(P^{-1}(\Z)\setminus U\).
Since \(|P(z)|\gg|z|^{\deg P}\) for sufficiently large \(|z|\), we may set \(X=c_0R^{\deg P}\) with \(c_0>0\) sufficiently small depending only on \(P\).
For all sufficiently large \(R\), these fibers then lie in \(\{|z|\le R\}\). Since fibers over distinct \(n\) are disjoint, we obtain \(\#\{z\in P^{-1}(\Z)\setminus U:|z|\le R\}\ge cR^{\deg P}\).
\end{proof}

\begin{proposition}\label{prop:decomp-unique}
Suppose that \(\calZ\subseteq\C\) contains a finite union \(U=\bigcup_{i=1}^{m}Q_i^{-1}(\Z)\), where each \(Q_i\in\C[z]\)
is nonconstant, and that \(\#\{z\in\calZ\setminus U:|z|\le R\}=o(R)\) as \(R\to\infty\). Then
\begin{equation}\label{eq:canonical-union}
 U=\bigcup_{\substack{P\in\C[z]\setminus\C\\ P^{-1}(\Z)\subseteq\calZ}} P^{-1}(\Z),
\end{equation}
so \(\calZ\) uniquely determines both the union \(U\) and its complement \(\calZ\setminus U\).
\end{proposition}
\begin{proof}
For every nonconstant polynomial \(P\) with \(P^{-1}(\Z)\subseteq\calZ\), we have
\(\{z\in P^{-1}(\Z)\setminus U:|z|\le R\}\subseteq\{z\in\calZ\setminus U:|z|\le R\}\). If
\(P^{-1}(\Z)\not\subseteq U\), Lemma~\ref{lem:finite-cover} gives a lower bound of \(cR^{\deg P}\ge cR\), contradicting
the hypothesis \(o(R)\). Hence \(P^{-1}(\Z)\subseteq U\), so the union on the right-hand side of~\eqref{eq:canonical-union} is contained in \(U\). Conversely, each \(Q_i\) occurs in that union, giving the reverse inclusion. Thus \(\calZ\) uniquely
determines both \(U\) and \(\calZ\setminus U\).
\end{proof}

For each \(k\ge2\), let \(b_k\) be the exponent furnished by Proposition~\ref{prop:counts} when the ambient torus has
dimension \(k\), and set
\begin{equation}\label{eq:rank-exponent}
 B_0=B_1=0,\qquad B_r=\max_{2\le k\le r}b_k=\max\{B_{r-1},b_r\}\quad(r\ge2).
\end{equation}
Since every quotient torus has dimension at most \(r\), the same exponent \(B_r\) applies to the counts at every
stage of the recursion. We now complete the proof of Theorem~\ref{thm:structure}.

\begin{proof}[Proof of Theorem~\ref{thm:structure}]
If \(r\le1\) or \(V=\varnothing\), then \(\PsiQ^{-1}(V)\) is empty or finite by Section~\ref{subsec:phase-group}. We may
take \(m=0\), with \(B_r\) still given by~\eqref{eq:rank-exponent}. The empty union is the only possibility,
since \(P^{-1}(\Z)\) is infinite for every nonconstant polynomial \(P\). Assume henceforth that \(r\ge2\) and \(V\ne\varnothing\). Set
\(V_{(1)}=V\) and \(\vct{q}_{(1)}=\vct{q}\). We use the finite index set \(A\) of Section~\ref{subsec:construction} and
the notation \(Y_{\vct{\kappa}}=W_{\vct{\kappa}}^{\cf}\setminus\mathcal B(W_{\vct{\kappa}},\vct{q}_{\vct{\kappa}})\)
of Proposition~\ref{prop:reg-decomp}.

Fix \(\vct{\kappa}\in A\). By Section~\ref{subsec:construction}, we have \(2\le r_{\vct{\kappa}}\le r\) and
\(\dim V_{\vct{\kappa}}\le r_{\vct{\kappa}}-1\), and \(\vct{q}_{\vct{\kappa}}\) satisfies~\eqref{eq:independence}. By
Proposition~\ref{prop:counts}(i), there is a constant \(C_{\vct{\kappa},1}\ge0\) independent of \(R\) such that, for
all \(R\ge2\),
\begin{equation}\label{eq:indexed-off-target-count}
 \#\{z:|z|\le R,\ \Psi_{\vct{q}_{\vct{\kappa}}}(z)\in U(V_{\vct{\kappa}})\}
 \le C_{\vct{\kappa},1}\log^{b_{r_{\vct{\kappa}}}} R.
\end{equation}
By Lemma~\ref{lem:directions} and Proposition~\ref{prop:finite-arithmetic-targets}, the set \(W_{\vct{\kappa}}^{\pos}\) is
closed and \(\mathcal B(W_{\vct{\kappa}},\vct{q}_{\vct{\kappa}})\) is finite. Thus
\(Y_{\vct{\kappa}}=W_{\vct{\kappa}}\setminus(W_{\vct{\kappa}}^{\pos}\sqcup\mathcal B(W_{\vct{\kappa}},\vct{q}_{\vct{\kappa}}))\)
is constructible and \(Y_{\vct{\kappa}}\subseteq W_{\vct{\kappa}}^{\cf}\). For every
\(\vct{\beta}\in Y_{\vct{\kappa}}\), we have \(\vct{\beta}\notin\mathcal B(\vct{q}_{\vct{\kappa}})\), so~\eqref{eq:nonarithmetic-bound} gives
\(\#\Phi_{\vct{q}_{\vct{\kappa}}}^{-1}(\vct{\beta})\le K_{\vct{\kappa}}:=d_{\vct{\kappa}} D_{\vct{q}_{\vct{\kappa}}}^{\,2}\).
Since \(\dim W_{\vct{\kappa}}\le r_{\vct{\kappa}}-2\), we may apply Proposition~\ref{prop:counts}(ii) to
\((W_{\vct{\kappa}},Y_{\vct{\kappa}},K_{\vct{\kappa}})\). It gives a constant \(C_{\vct{\kappa},2}\ge0\) such that, for
all \(R\ge2\),
\begin{equation}\label{eq:indexed-coset-complement-count}
 \#\{z:|z|\le R,\ \Phi_{\vct{q}_{\vct{\kappa}}}(z)\in Y_{\vct{\kappa}}\}
 \le C_{\vct{\kappa},2}\log^{b_{r_{\vct{\kappa}}}} R.
\end{equation}

Intersect both sides of~\eqref{eq:irregular-cover} with the closed disk \(\{|z|\le R\}\).
Combining~\eqref{eq:indexed-off-target-count}--\eqref{eq:indexed-coset-complement-count} with \(b_{r_{\vct{\kappa}}}\le B_r\) and
\(\log R\ge\log 2>0\), and using the finiteness of \(A\), we obtain a constant \(C_{V,\vct{q}}>0\) independent of \(R\)
such that, for every \(R\ge2\),
\begin{equation}\label{eq:irregular-count}
 \#\{z\in S(V,\vct{q}):|z|\le R\}\le C_{V,\vct{q}}\log^{B_r} R.
\end{equation}
Finally, by Proposition~\ref{prop:reg-decomp}(i), there are a finite set \(E_0\) and polynomials
\(Q_1,\ldots,Q_m\in\C[z]\) with \(1\le\deg Q_j\le\lfloor d/2\rfloor\) such that
\(\mathcal R(V,\vct{q})=E_0\sqcup\left(\bigcup_{j=1}^m Q_j^{-1}(\Z)\right)\subseteq\PsiQ^{-1}(V)\). Thus the remainder is
\(\calI=\PsiQ^{-1}(V)\setminus\bigcup_{j=1}^m Q_j^{-1}(\Z)=S(V,\vct{q})\sqcup E_0\).
By~\eqref{eq:irregular-count} and the finiteness of \(E_0\), we obtain \(\#\{z\in\calI:|z|\le R\}\le C\log^{B_r} R\) for
\(R\ge2\).

Since \((\log R)^{B_r}=o(R)\) as \(R\to\infty\), Proposition~\ref{prop:decomp-unique} applies with
\(\calZ=\PsiQ^{-1}(V)\) and \(U=\bigcup_{j=1}^{m}Q_j^{-1}(\Z)\).
Thus \(\calZ\) uniquely determines \(U\) and hence the remainder \(\calI=\calZ\setminus U\).
\end{proof}

Although \(\PsiQ^{-1}(V)\) uniquely determines the union \(U\) and the remainder \(\calI=\PsiQ^{-1}(V)\setminus U\),
the choice and number of polynomials \(Q_j\) representing \(U\) are generally not unique. For example, for every
integer \(m\ge2\) we have the partition \(P^{-1}(\Z)=\bigsqcup_{a=0}^{m-1}((P-a)/m)^{-1}(\Z)\).

\begin{example}\label{ex:sharp}
For any integer \(d\ge2\), let \(k=\lfloor d/2\rfloor\ge1\) and take
\[
 f(z)=e^{2\pi\ii z^k}-1,\qquad
 g_0(z)=e^{2\pi\ii z^{2k}}-1,\qquad
 g(z)=g_0(z)+(d-2k)e^{2\pi\ii z^d}f(z).
\]
When \(d=2k\), take the phase basis \(\vct{q}=(z^k,z^{2k})^{\mathsf T}\) with \(r=2\). When \(d=2k+1\), take
\(\vct{q}=(z^k,z^{2k},z^d)^{\mathsf T}\) with \(r=3\). Then \(\vct{q}\) satisfies~\eqref{eq:independence}, and the
largest degree of a phase occurring in \(f\) or \(g\) is \(d\). In the unique factorization domain \(\mathscr R_r\), the
elements corresponding to \(f\) and \(g\) are, respectively,
\[
 F=X_1-1,\qquad G=X_2-1+(d-2k)X_3(X_1-1)
\]
with the last summand of \(G\) omitted when \(d=2k\). Since \(F,G\) are coprime in \(\mathscr R_r\),
Lemma~\ref{lem:coprime-equiv} shows that \(f,g\) are coprime in \(\E\). Moreover, \(f(z)=0\) implies \(z^k\in\Z\) and hence
\(z^{2k}\in\Z\), so the common zero set of \(f\) and \(g\) is exactly \((z^k)^{-1}(\Z)\). The set \((z^k)^{-1}(\Z)\) has
\(1+2k\lfloor R^k\rfloor\) points in \(\{|z|\le R\}\), whereas a finite union of sets of the form \(Q^{-1}(\Z)\) with
\(\deg Q<k\) has only \(o(R^k)\) points there. Thus the degree bound \(\lfloor d/2\rfloor\) in
Theorem~\ref{thm:structure} is sharp for every \(d\ge2\).
\end{example}

\subsection{Counting common zeros with multiplicity}\label{subsec:weighted-counts}

We now extend the preceding unweighted count to counts with multiplicity and integrated counts for a coprime pair
\(f,g\in\E\) represented as in~\eqref{eq:pair}. Assign to each point \(a\) of the common zero set
\(\calZ=\{a\in\C:f(a)=g(a)=0\}\) the weight \(\mu(a)=\min\{\ord_a f,\ord_a g\}\). For any subset \(E\subseteq\calZ\), put
\(\mu_E(0)=\mu(0)\) if \(0\in E\) and \(\mu_E(0)=0\) otherwise.

\begin{definition}[{\cite[Section~2.3]{LW}}, {\cite[Chapter~I, Sections~1.1--1.3]{Hayman}}]\label{def:count}
For \(R>0\), define the counting function without multiplicity, the weighted counting function, and the integrated
counting function, respectively, by
\begin{align}
 \bar n_E(R)&=\#\{a\in E:|a|\le R\},\label{eq:unweighted-count}\\
 n_E(R)&=\sum_{\substack{a\in E\\|a|\le R}}\mu(a),\label{eq:weighted-count}\\
 N_E(R)&=\mu_E(0)\log R+\sum_{\substack{a\in E\\0<|a|\le R}}\mu(a)\log\frac{R}{|a|}\notag\\*
 &=\mu_E(0)\log R+\int_0^R\frac{n_E(\rho)-\mu_E(0)}{\rho}\dd\rho.\label{eq:integrated-count}
\end{align}
When \(E=\calZ\), we use the subscript \(\gcd\).
\end{definition}

By~\eqref{eq:integrated-count}, for every \(R\ge2\) we have
\begin{equation}\label{eq:integrated-difference}
 N_E(R)-N_E(2)=\int_2^R\frac{n_E(\rho)}{\rho}\dd\rho.
\end{equation}
The following lemma gives a uniform bound on the multiplicities of the zeros of an exponential polynomial.

\begin{lemma}\label{lem:multiplicity}
Let \(H(z)=\sum_{j=1}^s p_j(z)e^{q_j(z)}\), where \(p_j\in\C[z]\setminus\{0\}\) with \(m_j=\deg p_j\) and \(q_j\in\C[z]\)
with \(\deg q_j\le d\) for some \(d\ge1\). Assume that \(q_j-q_k\notin\C\) for all \(j\ne k\). Then, for every zero
\(a\in\C\) of \(H\),
\begin{equation}\label{eq:multiplicity-bound}
 \ord_a H\le s-1+\sum_{j=1}^{s}m_j+(d-1)\frac{s(s-1)}{2}.
\end{equation}
\end{lemma}
\begin{proof}
Let \(\phi_j=p_j e^{q_j}\). Repeated differentiation gives \(\phi_j^{(k)}=e^{q_j}A_{j,k}\), where \(A_{j,0}=p_j\) and
\(A_{j,k+1}=A_{j,k}'+q_j'A_{j,k}\). By induction, \(\deg A_{j,k}\le m_j+k(d-1)\). Thus the Wronskian has the form
\begin{equation}\label{eq:wronskian}
 \mathcal W(\phi_1,\ldots,\phi_s)
 =\det(\phi_j^{(k)})_{\substack{0\le k\le s-1\\1\le j\le s}}
 =e^{\sum_j q_j}D,\qquad
 \deg D\le\sum_{j=1}^{s}m_j+(d-1)\frac{s(s-1)}{2}.
\end{equation}
By Lemma~\ref{lem:independence}, the analytic functions \(\phi_1,\ldots,\phi_s\) are linearly independent over \(\C\),
so their Wronskian does not vanish identically. Thus \(D\not\equiv0\). Replacing the first column of \(\mathcal W\) by
the successive derivatives of \(H=\sum_{j=1}^s\phi_j\) leaves the determinant unchanged. If \(M=\ord_a H\ge s-1\),
every entry in this column is divisible by \((z-a)^{M-s+1}\), so \(M-s+1\le\ord_a\mathcal W=\ord_a D\le\deg D\). This
gives~\eqref{eq:multiplicity-bound}. If \(M<s-1\), the bound is immediate.
\end{proof}

For the coprime pair \(F,G\in\mathscr R_r\) in~\eqref{eq:pair}, let \(S=S(V(F,G),\vct{q})\), so that
\(\calZ\setminus S=\mathcal R(V(F,G),\vct{q})\).

\begin{theorem}\label{thm:gcd}
For the fixed decomposition above, there is a constant \(C>0\) independent of \(R\) such that, for every \(R\ge2\),
\begin{align}
 \bar n_S(R)&\le C\log^{B_r} R,\label{eq:structural-count}\\
 n_S(R)&\le C\log^{B_r} R,\qquad
 N_S(R)\le C\log^{B_r+1} R,\label{eq:main-count}
\end{align}
and consequently
\begin{equation}\label{eq:gcd-equality}
 N_{\gcd}(R)=N_{\calZ\setminus S}(R)+N_S(R)=N_{\calZ\setminus S}(R)+O(\log^{B_r+1} R).
\end{equation}
\end{theorem}
\begin{proof}
If \(r\le1\) or \(V(F,G)=\varnothing\), then \(S=\varnothing\) and the assertion is immediate. Assume that
\(r\ge2\) and \(V(F,G)\ne\varnothing\). Applying~\eqref{eq:irregular-count} to \(V_{(1)}=V(F,G)\)
gives~\eqref{eq:structural-count}. Expand \(F,G\) in distinct exponent vectors and substitute \(\PhiQ\).
By~\eqref{eq:independence}, the phases of the resulting terms are pairwise distinct modulo constants and have
degree at most \(d\). Lemma~\ref{lem:multiplicity} gives a constant \(M_*\ge0\) independent of \(a\) such that
\(\mu(a)=\min\{\ord_a f,\ord_a g\}\le M_*\) for every \(a\in\calZ\). Together with~\eqref{eq:structural-count}, this
gives \(n_S(R)\le M_*\bar n_S(R)\le C_1\log^{B_r} R\). Integrating
by~\eqref{eq:integrated-difference}, we obtain
\[
 N_S(R)=N_S(2)+\int_2^R\frac{n_S(\rho)}{\rho}\dd\rho
 \le N_S(2)+\frac{C_1}{B_r+1}\log^{B_r+1} R,
\]
which gives~\eqref{eq:main-count} after absorbing the finite constant \(N_S(2)\). Equation~\eqref{eq:gcd-equality}
follows from the additivity of the counting formula~\eqref{eq:integrated-count}.
\end{proof}

Finally, let \(D_0\) be a greatest common divisor of the nonzero elements \(F,G\in\mathscr R_r\). Write \(F=D_0 F_0\) and
\(G=D_0 G_0\), where \(F_0,G_0\in\mathscr R_r\) are coprime. Since \(D_0\) is unique up to a unit in \(\mathscr R_r^\times\), the zero set
\(Z_{D_0}=\{z\in\C:D_0(z,\PhiQ(z))=0\}\) is independent of the choice of \(D_0\). For \((F_0,G_0)\), let \(\calZ^0\) be the common zero set of
\(F_0\circ\PsiQ\) and \(G_0\circ\PsiQ\), and let \(S_0=S(V(F_0,G_0),\vct{q})\). Set
\(S^*=S_0\setminus Z_{D_0}\), so that
\(\calZ\setminus S^*=Z_{D_0}\cup(\calZ^0\setminus S_0)\).

\begin{corollary}\label{cor:common-factor}
Counting common zeros with their multiplicities for the original pair \(f,g\), we have, for every \(R\ge2\),
\[
 n_{S^*}(R)=O(\log^{B_r} R),\qquad N_{S^*}(R)=O(\log^{B_r+1} R).
\]
\end{corollary}
\begin{proof}
By the identity
\(\min\{\ord_a f,\ord_a g\}=\ord_a(D_0\circ\PsiQ)+\min\{\ord_a(F_0\circ\PsiQ),\ord_a(G_0\circ\PsiQ)\}\), the original
weights outside \(Z_{D_0}\) agree with those after removing the common factor. Since \(F_0,G_0\in\mathscr R_r\) are coprime, the proof of
Theorem~\ref{thm:gcd} applies directly to \((F_0,G_0)\) over \(\vct{q}\), so the counting functions of
\(S^*=S_0\setminus Z_{D_0}\) satisfy the bounds of Theorem~\ref{thm:gcd} with exponent \(B_r\).
\end{proof}

We conclude this section by deducing Corollary~\ref{cor:intro-nwy} for finite-order holomorphic curves in algebraic tori.
\begin{proof}[Proof of Corollary~\ref{cor:intro-nwy}]
By Hadamard's factorization theorem~\cite[Lectures~1 and~4]{Levin}, each coordinate of \(\Phi\) has the form \(e^{2\pi\ii q_j(z)}\) with \(q_j\in\C[z]\). Since \(\Phi\) is Zariski dense, \(\Phi=\PhiQ\) for a vector \(\vct{q}\in\C[z]^r\) satisfying~\eqref{eq:independence} with \(\max_j\deg q_j=d\). Taking \(V=\A^1\times Y\) gives \(\dim V=1+\dim Y\le r-1\) and \(\PsiQ^{-1}(V)=\Phi^{-1}(Y)\), so Theorem~\ref{thm:structure} yields the first assertion.

For the integrated count, if \(Y=\varnothing\) then \(N_\Phi(Y,R)\equiv0\). Otherwise, choose a nonzero Laurent polynomial \(F\) in the defining ideal of \(Y\). Since \(\Phi\) is Zariski dense, \(F\circ\Phi\not\equiv0\), so Lemma~\ref{lem:multiplicity} gives a uniform bound \(\mu_Y(a)\le\ord_a(F\circ\Phi)\le M_{\Phi,F}\) on the intersection multiplicities. Each set \(Q_j^{-1}(\Z)\) has \(O(R^{\deg Q_j})\) points in \(\{|z|\le R\}\). Combining these estimates with the polylogarithmic bound on \(\Phi^{-1}(Y)\setminus U\) and integrating against \(\dd R/R\) yields the stated estimate for \(N_\Phi(Y,R)\).
\end{proof}

\section{Finiteness under Schanuel's conjecture}\label{sec:schanuel}

In this section we prove that \(S(V,\vct{q})\) is finite under Conjecture~\ref{conj:schanuel} (Schanuel's conjecture), completing the proof of Theorem~\ref{thm:intro-schanuel}. Conjecture~\ref{conj:schanuel} is used only in Section~\ref{subsec:schanuel-quotients}, to pass to a quotient torus on which the phase values of an infinite subset lie in a fixed finite-dimensional \(\Q\)-vector subspace. The subsequent integer-point and \(p\)-adic interpolation arguments are unconditional.

\subsection{Reduction to finite phase rank}\label{subsec:schanuel-quotients}

For a complex vector \(\vct{a}=(a_1,\ldots,a_m)^{\mathsf T}\), write \(e^{\vct{a}}=(e^{a_1},\ldots,e^{a_m})^{\mathsf T}\).
Fix \(r\ge2\), a phase vector \(\vct{q}\in\C[z]^r\) satisfying~\eqref{eq:independence}, and a nonempty Zariski closed set \(V\subseteq\A^1\times\Gm^r\) with \(\dim V\le r-1\).

We first establish a relative form of Schanuel's inequality. For a finitely generated extension \(K\subseteq\C\) of \(\Q\) and a finite-dimensional \(\Q\)-vector subspace \(B\subseteq\C\), write
\[
 e^B=\{e^b:b\in B\},\qquad \delta_K(B)=\td_K K(B,e^B)-\dim_\Q B.
\]
For \(\vct{y}=(y_1,\ldots,y_h)^{\mathsf T}\in\C^h\), put \(\langle\vct{y}\rangle_{\Q}=\operatorname{span}_{\Q}\{y_1,\ldots,y_h\}\).

\begin{lemma}\label{lem:relative-transcendence-degree}
Under Conjecture~\ref{conj:schanuel}, there exist a finite-dimensional \(\Q\)-vector subspace \(E\subseteq\C\) and an algebraically closed subfield \(L\subseteq\C\) containing \(K(E,e^E)\) such that for all \(h\ge1\) and \(\vct{y}\in\C^h\),
\begin{equation}\label{eq:relative-transcendence-degree}
 \td_L L(\vct{y},e^{\vct{y}})\ge\dim_\Q\bigl((E+\langle\vct{y}\rangle_\Q)/E\bigr).
\end{equation}
\end{lemma}
\begin{proof}
Let \(b_1,\ldots,b_d\) be a \(\Q\)-basis of \(B\). For any \(b\in B\), clearing denominators expresses \((e^b)^N\) as a product of integer powers of the \(e^{b_j}\). Hence \(K(B,e^B)\) is algebraic over \(K(b_1,\ldots,b_d,e^{b_1},\ldots,e^{b_d})\). Conjecture~\ref{conj:schanuel} and the tower formula for transcendence degree give
\[
 \dim_\Q B\le\td_\Q K(B,e^B)=\td_\Q K+\td_K K(B,e^B),
\]
so \(\delta_K(B)\ge-\td_\Q K\). Since \(\delta_K\) takes integer values, we may choose a finite-dimensional subspace \(E\) on which it attains its minimum. Let \(L\) be the algebraic closure of \(K(E,e^E)\) in \(\C\).
Taking \(B=E+\langle\vct{y}\rangle_\Q\) and applying the tower formula gives
\[
 0\le\delta_K(B)-\delta_K(E)=\td_L L(\vct{y},e^{\vct{y}})-\dim_\Q(B/E),
\]
which is~\eqref{eq:relative-transcendence-degree}.
\end{proof}

To apply~\eqref{eq:relative-transcendence-degree} on a quotient torus, write \(\pi_A(\vct{X})=\vct{X}^A\) for an integer matrix \(A\) (the components are the characters corresponding to the rows of \(A\)).
For a tuple of phases \(\vct{q}_0=(q_{0,1},\ldots,q_{0,k})^{\mathsf T}\) and a set \(S_1\subseteq\C\), put
\(E(S_1,\vct{q}_0)=\operatorname{span}_\Q\{q_{0,j}(s):s\in S_1,\ 1\le j\le k\}\).

\begin{lemma}\label{lem:quotient-phase-rank}
Assume Conjecture~\ref{conj:schanuel}. For every infinite set \(S\subseteq\PsiQ^{-1}(V)\), there exist an infinite subset \(S_1\), a \(k\times r\) integer matrix \(A\), and a closed set \(U\subseteq\A^1\times\Gm^k\) such that the rows of \(A\) form a basis of a saturated sublattice of \(\Z^r\) and
\begin{equation}\label{eq:quotient-phase-values}
 2\le k\le r,\quad \dim U\le k-1,\quad
 \Psi_{A\vct{q}}(S_1)\subseteq U,\quad \dim_\Q E(S_1,A\vct{q})<\infty.
\end{equation}
Moreover, for every torus coset \(C\) contained in \(W(U)\), its preimage \(\pi_A^{-1}(C)\) is a torus coset contained in \(W(V)\).
\end{lemma}
\begin{proof}
Let \(K\) be the field generated over \(\Q\) by \(2\pi\ii\), the coefficients of the \(q_j\), and the coefficients of a set of polynomials defining \(V\). Take \(E,L\) as in Lemma~\ref{lem:relative-transcendence-degree}.
Fix \(s\in S\) and write \(\vct{y}=2\pi\ii\vct{q}(s)\) and \(\vct{w}=e^{\vct{y}}\). Since \(V\) is defined over \(L\) and \((s,\vct{w})\in V\),
\[
 \td_L L(\vct{y},\vct{w})\le\td_L L(s,\vct{w})\le\dim V\le r-1.
\]
By~\eqref{eq:relative-transcendence-degree}, there is a nonzero \(\vct{\alpha}\in\Z^r\) such that \(b=\vct{\alpha}\cdot\vct{y}\in E\).
The polynomial \(2\pi\ii\,\vct{\alpha}\cdot\vct{q}(Z)-b\in L[Z]\) vanishes at \(s\) and is nonconstant by~\eqref{eq:independence}. Hence \(s\in L\), so each \(y_j\in L\).

The lattice \(\Lambda_s=\{\vct{\alpha}\in\Z^r:\vct{\alpha}\cdot\vct{y}\in E\}\) is saturated. Write
\(H_s=\{\vct{\xi}\in\Gm^r:\vct{\xi}^{\vct{\alpha}}=1\ (\vct{\alpha}\in\Lambda_s)\}\) for the corresponding subtorus.
Extend a basis \(\vct{\alpha}_1,\ldots,\vct{\alpha}_h\) of \(\Lambda_s\) to a basis of \(\Z^r\).
The first \(h\) monomial coordinates \(\vct{w}^{\vct{\alpha}_j}\) lie in \(e^E\subseteq L\). The remaining \(r-h\) arguments \(\vct{\alpha}_j\cdot\vct{y}\in L\) are linearly independent over \(\Q\) modulo \(E\). By~\eqref{eq:relative-transcendence-degree}, their \(r-h\) exponentials are algebraically independent over \(L\).
In any Laurent polynomial defining \(V\), substitute \(z=s\) and the values of the first \(h\) monomial coordinates. The resulting polynomial vanishes at these \(r-h\) algebraically independent elements and hence is identically zero. It follows that
\begin{equation}\label{eq:quotient-fiber}
 \{s\}\times\vct{w}H_s\subseteq V
\end{equation}
(when \(h=r\), we have \(H_s=\{1\}\) and the inclusion still holds).

To apply Lemma~\ref{lem:directions} to a closed subset of an algebraic torus, discard the point \(s=0\) if it occurs, and write \(V^\times=V\cap(\Gm\times\Gm^r)\subseteq\Gm^{r+1}\).
If \(s\in S\setminus\{0\}\) and \(\dim H_s>0\), the left-hand side of~\eqref{eq:quotient-fiber} is the positive-dimensional coset \((s,\vct{w})(\{1\}\times H_s)\) in \(\Gm^{r+1}\), contained in \(V^\times\).
Let \(\mathscr J\) be the finite family of subtori given by Lemma~\ref{lem:directions} for \(V^\times\). Then for some \(J\in\mathscr J\) we have \(\{s\}\times\vct{w}H_s\subseteq(s,\vct{w})J\subseteq V^\times\).
Write \(\{1\}\times H\) for the identity component of \(J\cap(\{1\}\times\Gm^r)\). Since \(H_s\) is connected, we have \(H_s\subseteq H\) and \(\{s\}\times\vct{w}H\subseteq V\).
Only finitely many subtori \(H\) arise, since \(\mathscr J\) is finite (we include the trivial subgroup to cover the case \(H_s=\{1\}\)).
Thus there are a fixed \(H\) and an infinite subset \(S_1\subseteq S\) such that \(H_s\subseteq H\) and \(\{s\}\times\vct{w}H\subseteq V\) for every \(s\in S_1\).

Let the rows of \(A\) be a \(\Z\)-basis of \(L_H\), and put \(k=\rk L_H\). The inclusion \(H_s\subseteq H\) gives \(L_H\subseteq\Lambda_s\), so \((A\vct{q})_j(s)\in(2\pi\ii)^{-1}E\) and hence \(\dim_\Q E(S_1,A\vct{q})<\infty\).
In the torus coordinates of Lemma~\ref{lem:quotient}, \(\pi_A\) is the projection onto the first \(k\) coordinates. Expand the defining polynomials of \(V\) in the remaining \(r-k\) torus variables, and let \(U\subseteq\A^1\times\Gm^k\) be the common zero set of all their coefficients. The same linear independence of characters used in~\eqref{eq:character-sums} gives
\[
 (z,\pi_A(\vct{\xi}))\in U \quad\Longleftrightarrow\quad \{z\}\times\vct{\xi}H\subseteq V.
\]
It follows that \(\Psi_{A\vct{q}}(S_1)\subseteq U\) and \(U\times\Gm^{r-k}\subseteq V\), so \(\dim U+r-k\le r-1\).
The first coordinate ranges over the infinite set \(S_1\), giving \(\dim U\ge1\) and hence \(k\ge2\).
Finally, if \(C\subseteq W(U)\) is a torus coset, the equivalence above gives \((z,\vct{\xi})\in V\) for every \(z\in\C\) and \(\vct{\xi}\in\pi_A^{-1}(C)\).
Thus \(\pi_A^{-1}(C)\subseteq W(V)\), and in the chosen coordinates \(\pi_A^{-1}(C)=C\times\Gm^{r-k}\) is again a torus coset.
\end{proof}

\subsection{Integer points on a rational curve}\label{subsec:integer-label-curve}

We continue to write \(\vct{q},V\) for the phase vector \(A\vct{q}\) and the closed set \(U\subseteq\A^1\times\Gm^k\) from Lemma~\ref{lem:quotient-phase-rank},
and let \(r\) denote the dimension of the quotient torus. Take an infinite set \(S\subseteq\PsiQ^{-1}(V)\) and assume that \(\vct{q}\) satisfies~\eqref{eq:independence},
that \(\dim V\le r-1\), and that
\begin{equation}\label{eq:quotient-rank}
 E_S=E(S,\vct{q}),\qquad \dim_\Q E_S<\infty.
\end{equation}
Choose a \(\Q\)-basis \(c_1,\ldots,c_m\) of \(E_S\) and write each \(q_j(s)\) uniquely as
\(q_j(s)=\sum_{i=1}^{m}c_i u_{ji}(s)\) with \(u_{ji}(s)\in\Q\).
For \(P\in\C[Z]\) and a positive integer \(D\), write \(n(s)=P(s)\) and \(M_{ji}(s)=D u_{ji}(s)\), and use coordinates \(T,(M_{ji})_{j,i}\) on \(\A^{1+rm}\).

\begin{lemma}\label{lem:integer-labels}
There exist a nonconstant polynomial \(P\), a positive integer \(D\), an infinite subset \(S_0\subseteq S\), and a geometrically integral affine curve
\(B\subseteq\A^{1+rm}\) defined over \(\Q\) such that the coordinate projection \(T:B\to\A^1\) is a nonconstant finite morphism and
\begin{equation}\label{eq:integer-labels}
 \bigl(n(s),(M_{ji}(s))_{j,i}\bigr)\in B\cap\Z^{1+rm},\qquad
 q_j(s)=\frac1D\sum_{i=1}^{m}c_i M_{ji}(s)\quad(s\in S_0).
\end{equation}
\end{lemma}
\begin{proof}
Let \(Y\) be the Zariski closure of the projection of \(V\) to \(\Gm^r\). Since \(\dim Y\le\dim V\le r-1\), the closed subset \(Y\) is proper.
By~\eqref{eq:quotient-rank}, every \(s\in S\) satisfies \(\PhiQ(s)\in\Gamma:=(e^{2\pi\ii E_S})^r\).
The group \(\Gamma\) has finite rank because some positive power of each of its elements belongs to the finitely generated group \(\langle e^{2\pi\ii c_1},\ldots,e^{2\pi\ii c_m}\rangle^r\subset(\C^\times)^r\).
By Laurent's theorem~\cite[p.~307, Theorem~2]{Laurent}, \(Y\cap\Gamma\) is contained in a finite union of torus cosets contained in \(Y\).
Hence there is an infinite subset \(S'\subseteq S\) such that \(\PhiQ(S')\) lies in one of these cosets of a proper subtorus.
Choose a nonzero character \(\vct{\alpha}\in\Z^r\) whose restriction to this subtorus is identically \(1\). Then there is a \(b\in\C\) such that \(\PhiQ(s)^{\vct{\alpha}}=e^{2\pi\ii b}\) for every \(s\in S'\).
As in~\eqref{eq:point-return}, the polynomial \(P(Z)=\vct{\alpha}\cdot\vct{q}(Z)-b\) thus satisfies \(P(s)\in\Z\) for \(s\in S'\).
By~\eqref{eq:independence}, \(P\) is nonconstant and has finite fibers, so \(P(S')\) is an infinite set of integers and \(m=\dim_\Q E_S\ge1\).

For \(s\in S'\), each rational number \(u_{ji}(s)\) satisfies a monic equation whose coefficients are rational polynomials in \(n=P(s)\). We construct these equations to bound the denominators of the \(u_{ji}(s)\) uniformly.

First choose \(\sigma_1,\ldots,\sigma_m\in\operatorname{Aut}(\C/\Q)\) such that the matrix \(G=(\sigma_a(c_i))_{a,i}\) is invertible.
If this were impossible, all the row vectors \((\sigma(c_1),\ldots,\sigma(c_m))\) would lie in a proper linear subspace. Among the nonzero relations \(\sum_i b_i\sigma(c_i)=0\) valid for all \(\sigma\), choose one with the fewest nonzero coefficients and normalize one coefficient to \(1\).
For every \(\tau\in\operatorname{Aut}(\C/\Q)\), minimality gives \(\tau(b_i)=b_i\). The fixed field of \(\operatorname{Aut}(\C/\Q)\) is \(\Q\), so \(b_i\in\Q\).
Taking \(\sigma=\mathrm{id}\) contradicts the linear independence of \(c_1,\ldots,c_m\) over \(\Q\).

Next, for a complex polynomial \(Q\), let \(Q^\sigma\) denote the polynomial obtained by applying \(\sigma\) to its coefficients. For \(s\in S'\), put \(n=P(s)\). Since \(n,u_{ji}(s)\in\Q\), we have
\[
 P^{\sigma_a}(\sigma_a(s))=n,\qquad
 q_j^{\sigma_a}(\sigma_a(s))=\sum_{i=1}^{m} G_{ai}\,u_{ji}(s)\qquad(1\le a\le m).
\]
Consider the \(\C[T]\)-algebra \(\mathscr B=\C[T,Z_1,\ldots,Z_m]/(P^{\sigma_a}(Z_a)-T:1\le a\le m)\).
Each \(P^{\sigma_a}\) is nonconstant. Dividing by its leading coefficient gives a monic equation for each \(Z_a\), so \(\mathscr B\) is finite over \(\C[T]\).
Consequently, each entry of the column vector obtained by applying \(G^{-1}\) to \((q_j^{\sigma_a}(Z_a))_a\) is integral over \(\C[T]\) and hence satisfies a polynomial equation
\(F_{ji}(T,U)=0\) with \(F_{ji}\in\C[T,U]\) monic in \(U\). Evaluating at \(T=n\) and \(Z_a=\sigma_a(s)\) gives \(F_{ji}(n,u_{ji}(s))=0\).

Third, on the finite-dimensional \(\Q\)-vector space spanned by \(1\) and the coefficients of all the \(F_{ji}\), choose a \(\Q\)-linear map \(\ell\) to \(\Q\) with \(\ell(1)=1\).
Applying \(\ell\) to the coefficients of \(F_{ji}\) gives a polynomial \(f_{ji}\in\Q[T,U]\) that is again monic in \(U\).
Since \(n,u_{ji}(s)\in\Q\), applying \(\ell\) to the equality \(F_{ji}(n,u_{ji}(s))=0\) yields
\[
 f_{ji}\bigl(n,u_{ji}(s)\bigr)=0\qquad(s\in S',\ n=P(s)).
\]
Choose a positive integer \(D\) that clears the denominators of the coefficients of all the \(f_{ji}\). For every integer \(n\), the polynomial \(D f_{ji}(n,U)\) has integer coefficients and leading coefficient \(D\).
The rational root theorem gives \(M_{ji}(s)=D u_{ji}(s)\in\Z\) for all \(s\in S'\).

Finally, put \(e_{ji}=\deg_U f_{ji}\). In coordinates \((T,(M_{ji}))\), the equation \(D^{e_{ji}}f_{ji}(T,M_{ji}/D)=0\) is monic in \(M_{ji}\).
Hence the projection of their common zero set to the \(T\)-axis is finite, and each irreducible component has dimension at most \(1\).
Since \(P(S')\) is infinite, some one-dimensional complex irreducible component \(B\) contains infinitely many of these integer points. By Lemma~\ref{lem:nonrational-curve}, \(B\) is defined over \(\Q\) and its reduced model over \(\Q\) is geometrically integral.
The coordinates \(M_{ji}\) still satisfy the monic equations above on \(B\), so \(T:B\to\A^1\) is a finite morphism.
Put \(S_0=\{s\in S':(P(s),(M_{ji}(s))_{j,i})\in B\}\). Then \(S_0\) is infinite, and the finiteness of every fiber of \(P\) implies that \(T\) is nonconstant on \(B\).
\end{proof}

\subsection{\texorpdfstring{\(p\)}{p}-adic interpolation and Ax's theorem}\label{subsec:padic-interpolation}

Lemma~\ref{lem:integer-labels} gives infinitely many integer points on the curve \(B\). To obtain functional identities from the polynomial equations satisfied at these points,
we choose an accumulation point of these integer points in the \(p\)-adic topology and interpolate the exponentials locally near that point.

Let \(B\subseteq\A^{1+rm}\) be a geometrically integral curve defined over \(\Q\), with nonconstant first coordinate \(T\) and remaining coordinates \(M_{ji}\).
Fix \(g_1,\ldots,g_m\in\C^\times\). For \(P\in B\cap\Z^{1+rm}\), define
\[
 w_j(P)=\prod_{i=1}^{m}g_i^{M_{ji}(P)},\qquad \vct{w}(P)=\bigl(w_1(P),\ldots,w_r(P)\bigr)^{\mathsf T}.
\]

\begin{lemma}\label{lem:interpolated-arc}
Let \(\mathcal P\subseteq B\cap\Z^{1+rm}\) be an infinite set, and let \(Y\subseteq\A^1\times\Gm^r\) be Zariski closed.
If \((T(P),\vct{w}(P))\in Y\) for every \(P\in\mathcal P\), then there is a torus coset \(C\subseteq W(Y)\)
for which the set \(\{P\in\mathcal P:\vct{w}(P)\in C\}\) is infinite.
\end{lemma}
\begin{proof}
Let \(K\) be the field generated over \(\Q\) by the \(g_i\) and the coefficients of a set of defining polynomials for \(Y\).
By Cassels's embedding theorem~\cite[Theorem~I]{Cassels}, there are an odd prime \(p\) and a field embedding \(\iota:K\hookrightarrow\Q_p\)
such that \(G_i=\iota(g_i)\in\Z_p^\times\) for every \(i\). Put \(h=p-1\). Then \(G_i^h\in1+p\Z_p\) for every \(i\), so
\[
 \lambda_i=h^{-1}\log_p(G_i^h)\in p\Z_p.
\]
Pass to an infinite subset of \(\mathcal P\) on which each \(M_{ji}(P)\) has a fixed residue class modulo \(h\), and let \(d_{ji}\) be an integer representing that class.

Normalizing the projective closure of \(B\) gives a smooth projective curve \(\overline B^\nu\).
After we discard the finitely many singular points of \(B\), each remaining rational point lifts uniquely to a point of \(\overline B^\nu(\Q_p)\), as in the lifting of smooth points in Lemma~\ref{lem:rational-normalization}.
By compactness of \(\overline B^\nu(\Q_p)\), we can choose a sequence of distinct points \(P_\nu\) converging there to a point \(P_*\).
In projective coordinates \([1:T:(M_{ji})]\), the integer points all lie in the compact set \(\Z_p^{1+rm}\subseteq\A^{1+rm}(\Q_p)\).
The normalization morphism is continuous and \(\Z_p^{1+rm}\) is closed in \(\PP^{1+rm}(\Q_p)\), so the image of \(P_*\) in the projective closure still lies in \(\Z_p^{1+rm}\).
Consequently \(T,M_{ji}\) are all regular at \(P_*\). Choose a local parameter \(x\) at \(P_*\) with \(x(P_*)=0\). By the \(p\)-adic implicit function theorem, there is a \(p\)-adic disk \(\Delta\) centered at \(0\)
on which \(T,M_{ji}\) all have convergent power series expansions. Since \(M_{ji}(P_*)\in\Z_p\) and \(\Z_p\) is open, we may shrink \(\Delta\) so that \(M_{ji}(\Delta)\subseteq\Z_p\).
After discarding finitely many terms, we have \(x(P_\nu)\in\Delta\) and \(x(P_\nu)\to0\).

On \(\Delta\), define
\[
 y_j(x)=\sum_{i=1}^{m}\lambda_i\bigl(M_{ji}(x)-d_{ji}\bigr),\qquad
 w_{p,j}(x)=\Bigl(\prod_{i=1}^{m}G_i^{d_{ji}}\Bigr)\exp_p\bigl(y_j(x)\bigr).
\]
The local exponential converges because \(y_j(x)\in p\Z_p\). At the chosen integer points, each \((M_{ji}(P_\nu)-d_{ji})/h\) is an integer.
Since \(\exp_p\) and \(\log_p\) are inverses on \(p\Z_p\) and \(1+p\Z_p\), respectively, this gives \(w_{p,j}(x(P_\nu))=\iota(w_j(P_\nu))\).
Write \(\vct{w}_p=(w_{p,1},\ldots,w_{p,r})^{\mathsf T}\), and embed the coefficients of the defining polynomials of \(Y\) in \(\Q_p\) via \(\iota\).
Substituting \((T(x),\vct{w}_p(x))\) into each defining polynomial gives a convergent power series that vanishes along the sequence of distinct points \(x(P_\nu)\) tending to \(0\). By the identity theorem, each of these series vanishes identically.

To compute the dimension of the Zariski closure of \((T,\vct{w}_p)\), take \(k=\overline{\Q_p}\) as the field of constants and work in the formal differential field \(k((x))\).
Local expansion on the normalization at \(P_*\) gives an embedding \(k(B)\hookrightarrow k((x))\), so \(T\) remains nonconstant, and all the \(M_{ji},y_j\) are algebraic over \(k(T)\).
Write \(\vct{y}=(y_1,\ldots,y_r)^{\mathsf T}\). Set
\[
 \Lambda=\{\vct{\alpha}\in\Z^r:\vct{\alpha}\cdot\vct{y}\in k\},\qquad \rho=r-\rk\Lambda,
\]
and let \(H_\Lambda\) denote the subtorus corresponding to this saturated lattice. Since \(w'_{p,j}/w_{p,j}=y'_j\), each \(\vct{\alpha}\in\Lambda\) satisfies
\((\vct{w}_p^{\vct{\alpha}})'/\vct{w}_p^{\vct{\alpha}}=(\vct{\alpha}\cdot\vct{y})'=0\).
It follows that \(\vct{w}_p^{\vct{\alpha}}\) is constant in the characteristic-zero field \(k((x))\) of formal Laurent series.
Choose any point \(P_0\) of the sequence and write \(\vct{\xi}=\vct{w}(P_0)\in(K^\times)^r\) for its original complex value. The constant just obtained equals \(\iota(\vct{\xi})^{\vct{\alpha}}\).
Thus the Zariski closure of \((T,\vct{w}_p)\) is contained in \(\A^1_k\times\iota(\vct{\xi})H_{\Lambda,k}\) and has dimension at most \(1+\rho\).

If \(\rho>0\), choose \(\rho\) of the \(y_j\) that are linearly independent over \(\Q\) modulo constants. For each selected index, \(w_{p,j}/w_{p,j}(0)\) is the formal exponential of the series \(y_j-y_j(0)\), whose constant term is zero.
The one-variable formal power series corollary of Ax's theorem~\cite[Corollary~1 to Theorem~3]{Ax} gives
\[
 \rho+1\le\td_k k(\vct{y},\vct{w}_p)\le\td_k k(T,\vct{y},\vct{w}_p)=\td_k k(T,\vct{w}_p)\le1+\rho.
\]
If \(\rho=0\), then \(\vct{w}_p\) is constant and \(T\) is nonconstant, so again \(\td_k k(T,\vct{w}_p)=1+\rho\).
Since \(\A^1_k\times\iota(\vct{\xi})H_{\Lambda,k}\) is irreducible and closed of dimension \(1+\rho\), we obtain
\[
 \overline{(T,\vct{w}_p)}^{\Zar}=\A^1_k\times\iota(\vct{\xi})H_{\Lambda,k}\subseteq Y_k,
\]
where \(Y_k\) is cut out by the defining polynomials of \(Y\) after applying \(\iota\) to their coefficients.

Since \(H_\Lambda\) is defined by character equations with integer coefficients and \(\vct{\xi}\in(K^\times)^r\), restricting the defining polynomials of \(Y\) to \(\A^1\times\vct{\xi}H_\Lambda\)
gives Laurent polynomials with coefficients in \(K\) in monomial coordinates on the torus. All their coefficients vanish under the embedding \(\iota\) and hence already vanish in \(K\). Thus \(C=\vct{\xi}H_\Lambda\subseteq W(Y)\).
For each point \(P_\nu\) of the sequence, the character identities proved above give \(\iota(\vct{w}(P_\nu)^{\vct{\alpha}})=\iota(\vct{\xi}^{\vct{\alpha}})\) for all \(\vct{\alpha}\in\Lambda\).
The injectivity of \(\iota\) again gives \(\vct{w}(P_\nu)\in C\). Since the sequence is infinite, the lemma follows.
\end{proof}

\subsection{Proof of Theorem~\ref{thm:intro-schanuel}}\label{subsec:coset-pullback}

Assume that \(r\ge2\), that \(\vct{q}\in\C[z]^r\) satisfies~\eqref{eq:independence}, and that the closed set \(V\subseteq\A^1\times\Gm^r\) satisfies \(\dim V\le r-1\).
We now pull the coset obtained from Lemma~\ref{lem:interpolated-arc} on the curve \(B\) back to \(W(V)\).

\begin{proposition}\label{prop:finite-rank}
If an infinite set \(S\subseteq\PsiQ^{-1}(V)\) satisfies~\eqref{eq:quotient-rank}, then there is a torus coset \(C\subseteq W(V)\)
such that \(S\cap\PhiQ^{-1}(C)\) is infinite.
\end{proposition}
\begin{proof}
Take the nonconstant polynomial \(P\), the positive integer \(D\), the curve \(B\), and the infinite subset \(S_0\subseteq S\) from Lemma~\ref{lem:integer-labels}, and put
\[
 \rho_P(z,\vct{\xi})=\bigl(P(z),\vct{\xi}\bigr),\qquad Y=\rho_P(V).
\]
Since \(P\) is nonconstant, \(\rho_P\) is a finite morphism, so \(Y\) is closed. For a fixed \(\vct{\xi}\in\Gm^r\), write
\(V_{\vct{\xi}}=\{z:(z,\vct{\xi})\in V\}\). Then \(Y_{\vct{\xi}}=P(V_{\vct{\xi}})\).
Every closed subset of the affine line is either finite or the whole line, and every nonconstant complex polynomial is surjective. It follows that
\begin{equation}\label{eq:coefficient-target-pullback}
 \vct{\xi}\in W(Y)
 \quad\Longleftrightarrow\quad P(V_{\vct{\xi}})=\A^1
 \quad\Longleftrightarrow\quad V_{\vct{\xi}}=\A^1
 \quad\Longleftrightarrow\quad\vct{\xi}\in W(V).
\end{equation}

Put \(g_i=e^{2\pi\ii c_i/D}\) for \(1\le i\le m\). By~\eqref{eq:integer-labels}, each \(s\in S_0\) gives an integer point
\((P(s),(M_{ji}(s))_{j,i})\) of \(B\) satisfying \(e^{2\pi\ii q_j(s)}=\prod_{i=1}^m g_i^{M_{ji}(s)}\) and \((P(s),\PhiQ(s))\in Y\).
Let \(\mathcal P\) be the set of these integer points. It is infinite because \(P(S_0)\) is infinite.
By Lemma~\ref{lem:interpolated-arc}, there is a torus coset \(C\) contained in \(W(Y)\) such that the torus coordinates of infinitely many points of \(\mathcal P\) lie in \(C\).
Distinct integer points correspond to distinct \(s\in S_0\), so \(S_0\cap\PhiQ^{-1}(C)\) is infinite. By~\eqref{eq:coefficient-target-pullback}, we have \(C\subseteq W(V)\).
\end{proof}

\begin{proof}[Proof of Theorem~\ref{thm:intro-schanuel}]
If \(r\le1\) or \(V=\varnothing\), then \(\PsiQ^{-1}(V)\) is empty or finite by Section~\ref{subsec:phase-group}, so assume \(r\ge2\) and \(V\ne\varnothing\).
Fix any infinite set \(S\subseteq\PsiQ^{-1}(V)\).
Assuming Conjecture~\ref{conj:schanuel}, Lemma~\ref{lem:quotient-phase-rank} gives an infinite subset \(S_1\) and a closed set \(U\subseteq\A^1\times\Gm^k\) satisfying~\eqref{eq:quotient-phase-values}.
Since the matrix \(A\) has full row rank, \(A\vct{q}\) still satisfies~\eqref{eq:independence}.
Applying Proposition~\ref{prop:finite-rank} to \((U,A\vct{q},S_1)\) gives a torus coset \(C_1\subseteq W(U)\) for which \(S_1\cap\Phi_{A\vct{q}}^{-1}(C_1)\) is infinite.
By \(\pi_A\circ\PhiQ=\Phi_{A\vct{q}}\) and the last assertion of Lemma~\ref{lem:quotient-phase-rank}, we conclude that
\begin{equation}\label{eq:coset-extraction}
 \text{there is a torus coset }C=\pi_A^{-1}(C_1)\subseteq W(V)\qquad
 \text{with }\#\bigl(S\cap\PhiQ^{-1}(C)\bigr)=\infty.
\end{equation}

We now apply~\eqref{eq:coset-extraction} to each index \(\vct{\kappa}\in A\) in the covering~\eqref{eq:irregular-cover} of Proposition~\ref{prop:reg-decomp}.
By Section~\ref{subsec:construction}, \(r_{\vct{\kappa}}\ge2\), \(\dim V_{\vct{\kappa}}\le r_{\vct{\kappa}}-1\), and \(\vct{q}_{\vct{\kappa}}\) satisfies~\eqref{eq:independence}.
Fix \(\vct{\kappa}\) and abbreviate \(V=V_{\vct{\kappa}}\), \(\vct{q}=\vct{q}_{\vct{\kappa}}\), and \(W=W(V)\).
\begin{itemize}
 \item If \(S=\PsiQ^{-1}(U(V))\) were infinite, then by~\eqref{eq:mixed-target-split} every \(s\in S\) would satisfy \(\PhiQ(s)\notin W\), contradicting~\eqref{eq:coset-extraction}. Thus the first type of preimage is finite.
 \item If \(S=\PhiQ^{-1}(W^{\cf}\setminus\mathcal B(W,\vct{q}))\) were infinite, then \(\A^1\times W\subseteq V\) would give \(S\subseteq\PsiQ^{-1}(V)\), so we could again apply~\eqref{eq:coset-extraction}.
       If the resulting coset \(C\subseteq W\) has positive dimension, then \(C\subseteq W^{\pos}\), contradicting the definition of \(S\).
       If \(C=\{\vct{\beta}\}\) is a singleton, then \(\vct{\beta}\in W^{\cf}\setminus\mathcal B(W,\vct{q})\), and Proposition~\ref{prop:finite-arithmetic-targets} and~\eqref{eq:nonarithmetic-bound} give
       \(\#\PhiQ^{-1}(\vct{\beta})<\infty\), again contradicting~\eqref{eq:coset-extraction}. Thus the second type of preimage is also finite.
\end{itemize}
The right-hand side of~\eqref{eq:irregular-cover} is a finite union of finite sets, so \(S(V,\vct{q})\) is finite.
By Proposition~\ref{prop:reg-decomp}(i), adjoining the finite set \(E_0\) to \(S(V,\vct{q})\) leaves the remainder \(\calI=S(V,\vct{q})\sqcup E_0\) finite.
In particular, applying this to \(V=V(F,G)\) for a coprime pair \(f,g\in\E\) establishes Conjecture~\ref{conj:gen-shapiro}.
\end{proof}

\begin{corollary}\label{cor:schanuel-count}
Let \(f,g\in\E\) be nonzero and coprime, with the representations~\eqref{eq:pair}. Retain the notation \(S=S(V(F,G),\vct{q})\) and \(\mu(a)=\min\{\ord_a f,\ord_a g\}\) from Section~\ref{sec:ax}.
Under Conjecture~\ref{conj:schanuel}, the set \(S\) is finite. Set
\[
 M_S=\sum_{a\in S}\mu(a),\qquad
 C_S=-\sum_{a\in S\setminus\{0\}}\mu(a)\log|a|.
\]
Then for all sufficiently large \(R\),
\begin{equation}\label{eq:schanuel-exact-count}
 n_S(R)=M_S,\qquad N_S(R)=M_S\log R+C_S.
\end{equation}
\end{corollary}
\begin{proof}
When \(R\) exceeds the moduli of all points in \(S\), Definition~\ref{def:count} gives \(n_S(R)=M_S\).
By~\eqref{eq:integrated-count}, each nonzero point \(a\in S\) contributes \(\mu(a)\log R-\mu(a)\log|a|\).
If \(0\in S\), the origin contributes \(\mu(0)\log R\). Summing over the points gives~\eqref{eq:schanuel-exact-count} (both expressions are zero when \(S=\varnothing\)).
\end{proof}

The proof of Theorem~\ref{thm:intro-schanuel} uses Conjecture~\ref{conj:schanuel} only for the reduction to a finite-rank quotient in~\eqref{eq:quotient-phase-values}, established in Lemmas~\ref{lem:relative-transcendence-degree}--\ref{lem:quotient-phase-rank}.
When the phase values are known to lie in a fixed finite-dimensional \(\Q\)-vector subspace, Proposition~\ref{prop:finite-rank} applies unconditionally and gives the following corollary directly.

\begin{corollary}\label{cor:finite-rank-irregular}
Let \(r,\vct{q},V\) satisfy the hypotheses of this subsection. For every finite-dimensional \(\Q\)-vector subspace \(E\subseteq\C\), the set
\[
 \{s\in S(V,\vct{q}):q_j(s)\in E\ (1\le j\le r)\}
\]
is finite.
\end{corollary}
\begin{proof}
On both sides of~\eqref{eq:irregular-cover}, consider only the points satisfying \(q_j(s)\in E\) for \(1\le j\le r\).
By~\eqref{eq:child-phases-and-target}, the phases at each successor index are integer linear combinations of the phases at the preceding index. Hence, for every \(\vct{\kappa}\in A\),
each coordinate of \(\vct{q}_{\vct{\kappa}}\) still takes values in \(E\) at these points.
If, for some \(\vct{\kappa}\), either of the two types of preimage in~\eqref{eq:irregular-cover} contained infinitely many such points,
Proposition~\ref{prop:finite-rank} would give a torus coset \(C\) in \(W(V_{\vct{\kappa}})\) containing the torus coordinates of infinitely many of these points.
For either type of preimage, the argument in the proof of Theorem~\ref{thm:intro-schanuel} gives a contradiction. Taking the union over the finitely many indices proves the claim.
\end{proof}

\bigskip
\noindent
\emph{Q.-Y. Yao}\\
\textsc{Shantou University, Department of Mathematics,\\
Daxue Road No.~243, Shantou 515063, China}\\
\texttt{Emails: \href{mailto:22qyyao@stu.edu.cn}{22qyyao@stu.edu.cn}, \href{mailto:qingyeyao26@gmail.com}{qingyeyao26@gmail.com}}
\end{document}